\documentclass[11pt,reqno]{amsart}
\usepackage[T1]{fontenc}
\usepackage{lmodern,amsmath,amssymb,mathtools,enumitem}
\usepackage[margin=1in]{geometry}
\usepackage{microtype}
\usepackage{lineno}
\usepackage{xcolor}
\usepackage[colorlinks=true,linkcolor=blue!50!black,citecolor=blue!50!black,urlcolor=blue!50!black]{hyperref}
\hypersetup{pdftitle={Recovery of the initial state and coefficients from a single passive heat trace},pdfauthor={Yuanhang Liu and Haoyi Wu}}
\numberwithin{equation}{section}
\newtheorem{theorem}{Theorem}[section]
\newtheorem{lemma}[theorem]{Lemma}
\newtheorem{proposition}[theorem]{Proposition}
\newtheorem{corollary}[theorem]{Corollary}
\theoremstyle{definition}
\theoremstyle{remark}\newtheorem{remark}[theorem]{Remark}
\newcommand{\R}{\mathbb R}\newcommand{\C}{\mathbb C}\newcommand{\N}{\mathbb N}
\newcommand{\Om}{\Omega_\star}\newcommand{\cyl}{\mathcal C}
\newcommand{\Dspace}{D^{1,2}(\R^3)}
\newcommand{\HH}[2]{\mathcal H_{#1}(#2)}
\newcommand{\tr}{\gamma}\newcommand{\dd}{\,\mathrm dx}
\newcommand{\dxp}{\,\mathrm dx'}
\newcommand{\supp}{\operatorname{supp}}
\newcommand{\Span}{\operatorname{span}}\newcommand{\rank}{\operatorname{rank}}
\newcommand{\WL}{\mathcal W_L}
\newcommand{\mc}[1]{M^{\mathrm c}_{#1}}\newcommand{\ms}[1]{M^{\mathrm s}_{#1}}
\newcommand{\pc}[1]{\varphi^{\mathrm c}_{#1}}\newcommand{\ps}[1]{\varphi^{\mathrm s}_{#1}}
\newcommand{\capd}{\mathfrak d}\newcommand{\capb}{\mathfrak b}
\newcommand{\Newt}{\mathcal N}
\newcommand{\ind}{\mathbf1}
\newcommand{\norm}[1]{\left\|#1\right\|}

\DeclareMathOperator{\Ree}{Re}
\setlist[enumerate]{label=(\roman*),leftmargin=2em}
\title[Uniqueness from a passive heat trace]{Recovery of the initial state and coefficients\\ from a single passive heat trace}
\author[Yuanhang Liu]{Yuanhang Liu\textsuperscript{1,2,*}}
\author[Haoyi Wu]{Haoyi Wu\textsuperscript{3}}
\makeatletter
\let\originalsettitle\@settitle
\renewcommand{\@settitle}{\begingroup\let\uppercasenonmath\@gobble\originalsettitle\endgroup}
\g@addto@macro\@setauthors{%
  \begingroup\centering\footnotesize
  \textsuperscript{1}Qiuzhen College, Tsinghua University, Beijing 100084, China\par
  \textsuperscript{2}Institute for AI Industry Research (AIR), Tsinghua University, Beijing, China\par
  \textsuperscript{3}International College, China Agricultural University, Beijing, China\par
  \endgroup}
\makeatother
\thanks{\textsuperscript{*}Yuanhang Liu is the corresponding author}
\thanks{\textit{Email addresses.}\enspace
  \href{mailto:liuyh23@mails.tsinghua.edu.cn}{\nolinkurl{liuyh23@mails.tsinghua.edu.cn}} (Yuanhang Liu),
  \href{mailto:15321796539@163.com}{\nolinkurl{15321796539@163.com}} (Haoyi Wu)}
\date{}
\begin{document}
\begin{abstract}
We study the heat equation $a\partial_tu-\Delta u+qu=0$ in $\mathbb R^3$, with unknown initial state $f$, positive time coefficient $a$, and nonnegative absorption $q$. The functions $a-1$, $q$, and $f$ vanish outside a known bounded set. The data consist of the temperature on an enclosing surface over an arbitrary open interval of positive times. Consider two configurations with nonnegative, nonzero effective sources $\rho_j=a_jf_j$. If, after relabeling, $\rho_1\geq\rho_2$ and $q_1\leq q_2$, and if $a_1-a_2$ has a fixed sign, then equality of the traces implies equality of $f$, $a$, and $q$. In a finite cylinder with absorption independent of the vertical variable, sine and cosine tests give a matrix whose full column rank implies joint uniqueness when the effective-source and absorption differences lie in prescribed finite-dimensional spaces. As the vertical mode number tends to infinity, the rescaled cosine and sine weights converge to the differences between the two end values of the vertical derivative and of the field itself, respectively. For configurations with equal traces, the absorption difference in $L^\infty$ vanishes if, on a set of modes $\mathcal I$ with $\sum_{n\in\mathcal I}1/n=\infty$, the effective-source difference has zero sine and cosine moments and the corresponding moments of the reference field admit an exact, nondegenerate factorization through one or two fixed horizontal functions.
\end{abstract}
\maketitle

\section{Introduction}\label{sec:introduction}

Consider the Cauchy problem
\begin{equation}\label{eq:heat}
 a(x)\partial_tu-\Delta u+q(x)u=0
 \quad\text{in }\R^3\times(0,\infty),\qquad u(\cdot,0)=f .
\end{equation}
The initial state $f\in L^2(\R^3)$, the time coefficient $a$, and the absorption $q$ are unknown. The coefficient $a$ is bounded above and below by positive constants, and $q\in L^\infty(\R^3)$ is nonnegative. We write $c=a^{-1}$ for the diffusivity. We seek conditions under which the temperature on an enclosing surface determines $f$, $a$, and $q$.

Let $\Omega$ and $\Om$ be bounded, connected Lipschitz domains in $\R^3$ such that
\begin{equation}\label{eq:geometry}
 \overline{\Om}\Subset\Omega,\qquad G_\star:=\R^3\setminus\overline{\Om}\ \text{connected}.
\end{equation}
We assume that $\Om$ is known. For two configurations $(f_j,c_j,q_j)$, $j=1,2$, set
\begin{equation}\label{eq:effective-source}
 a_j=c_j^{-1},\qquad \rho_j=a_j f_j,
\end{equation}
and assume the common exterior conditions
\begin{equation}\label{eq:exterior}
 a_j=1,\qquad q_j=f_j=0\qquad\text{a.e. in }\R^3\setminus\Om .
\end{equation}
The supports of the contrasts may meet $\partial\Om$. For any nonempty open interval $I\subset(0,\infty)$ we denote the observation by
\begin{equation}\label{eq:data}
 \Lambda^I_{f,c,q}=\tr_{\partial\Omega}u\big|_I
 \in L^2_{\mathrm{loc}}\bigl(I;H^{1/2}(\partial\Omega)\bigr).
\end{equation}
We write $\Lambda_j^I$ for the observation corresponding to $(f_j,c_j,q_j)$.

The effective source $\rho=af$ arises already when $q=0$. In that case Chen, Jiang, Liu, Lo, and Tao \cite[Theorem~2.9]{ChenEtAl2026} obtained uniqueness for $f/\mu$ from a single boundary Dirichlet trace under a prescribed vertical profile for this quotient. With further assumptions on the initial state and the diffusivity near a known face, they recovered $f$ and the restriction of $\mu$ to the support of $f$. Their diffusivity $\mu$ corresponds to $c$ in \eqref{eq:heat}.

When $q$ is also unknown, it enters the same integral identity as $\rho$. Indeed, the Laplace transform $\widehat u_j(k)$ in time, evaluated at $k^2>0$, satisfies
\begin{equation}\label{eq:intro-resolvent}
 (-\Delta+q_j+k^2a_j)\widehat u_j(k)=\rho_j .
\end{equation}
If $\Lambda_1^I=\Lambda_2^I$, analyticity in time gives equality of the boundary traces for all $t>0$. Exterior Dirichlet uniqueness and continuation through the known region then give $\widehat u_1(k)=\widehat u_2(k)$ in $G_\star$. As $k\downarrow0$, the fields converge in $L^2_{\mathrm{loc}}(\R^3)$ to the finite-energy solutions $U_{0,j}$ of $(-\Delta+q_j)U_{0,j}=\rho_j$. Their difference thus vanishes in $G_\star$. Its Dirichlet trace on $\partial\Om$ is zero, and the global weak equation gives zero normal trace there as well. Green's identity yields
\begin{equation}\label{eq:intro-zero}
 \int_{\Om}\bigl[\rho_1-\rho_2-(q_1-q_2)U_{0,2}\bigr]v\dd=0
\end{equation}
for every $v\in H^1(\Om)$ satisfying $(-\Delta+q_1)v=0$ in $\Om$.

Suppose that each $\rho_j$ is nonnegative and nonzero, with $\rho_1\geq\rho_2$ and $q_1\leq q_2$ after relabeling. Since $U_{0,2}>0$, the two terms in brackets in \eqref{eq:intro-zero} are nonnegative. Choosing a positive solution $v$ gives $\rho_1=\rho_2$ and $q_1=q_2$. If $a_1-a_2$ has a fixed sign, the identity at any positive frequency then gives $a_1=a_2$, and hence $f_1=f_2$ (Theorem~\ref{thm:ordered}). The proof applies in any geometry satisfying \eqref{eq:geometry}. In a cylinder it also identifies the horizontal factors of contrasts with prescribed nonzero, nonnegative vertical profiles, even when the common backgrounds depend on all three variables (Theorem~\ref{thm:ordered-profiles}).

Now let $\Om=\omega\times(-L,L)$ and suppose the absorption depends only on $x'$ inside the cylinder. At each vertical frequency the same identity \eqref{eq:intro-zero} admits both a sine test and a cosine test. For a scalar absorption contrast, if the source difference is independent of $x_3$, any zero-mean mode eliminates the source term. If the pairing in \eqref{eq:scalar-nondegenerate} is nonzero, equality of the traces forces the two absorption amplitudes to coincide. Once the absorptions agree, a positive test shows that a source difference of fixed sign must vanish. For a one-parameter model of $a$, an $O(k^2)$ perturbation of a zero-frequency test then identifies the remaining amplitude under \eqref{eq:capacity-nondegenerate} (Theorems~\ref{thm:scalar} and~\ref{thm:capacity}).

For source and absorption contrasts in prescribed finite-dimensional spaces, the modal tests give the matrix \eqref{eq:matrix}. For a given pair of configurations, full column rank implies equality of the effective sources and absorptions if the measured traces agree. Full rank at a prescribed reference yields local uniqueness within the model class (Theorem~\ref{thm:finite} and Corollary~\ref{cor:local}). At high modes the rescaled cosine weights converge to the difference of the vertical derivatives at the two ends, and the rescaled sine weights to the difference of the field values (Theorem~\ref{thm:cap-asymptotics}). Under the vertical regularity assumption of Corollary~\ref{cor:high-sign}, the $n$th cosine weight has sign $(-1)^{n+1}$ for all sufficiently large $n$ on each compact set where the flux difference is strictly negative. At a prescribed mode, positivity of the horizontal resolvent gives a separate sign test in terms of the interior source and the cap flux (Proposition~\ref{prop:finite-sign}).

To treat absorption contrasts in $L^\infty(D)$ without a finite-dimensional restriction, we use a sequence of frequencies. Here $D$ may be the whole cross-section or a Lipschitz subdomain compactly contained in $\omega$. Theorem~\ref{thm:completeness} gives completeness for a fixed horizontal source at frequencies $\tau_n\to\infty$ satisfying $\sum_n\tau_n^{-1}=\infty$. Its proof applies the Blaschke condition to the normal trace of a Dirichlet resolvent. Theorem~\ref{thm:lowrank} then gives uniqueness of the absorption when the moments of the effective-source difference vanish and the reference weights admit a nondegenerate factorization through one or two fixed horizontal functions. Corollary~\ref{cor:full-chain} states the additional conditions for recovery of $f$ and $c$.

\subsection{Relation to earlier work}
For a parabolic problem with homogeneous Neumann conditions and a prescribed, sufficiently smooth initial state, Imanuvilov and Yamamoto \cite{ImanuvilovYamamoto2024} used a single Dirichlet observation on part of the boundary to determine the zeroth-order coefficient in a region where the initial state is positive. Imanuvilov, Kian, and Yamamoto \cite{ImanuvilovKianYamamoto2022} treated coefficients independent of one spatial variable by Carleman estimates. Kian \cite{Kian2022} studied simultaneous recovery of several parameters in diffusion equations from a single measurement, and Feizmohammadi \cite{Feizmohammadi2025} recovered coefficients and initial data in one dimension from observation at a fixed point. For fractional diffusion, Deng, Feizmohammadi, Jin, and Kian \cite{DengEtAl2026} studied simultaneous recovery from passive data.

A related source--coefficient problem occurs in thermoacoustic tomography, where the unknowns include both the initial pressure and the sound speed \cite{LiuUhlmann2015}. Kian and Liu \cite{KianLiu2026} obtained uniqueness and stability for classes of piecewise constant sound speeds. Low-frequency integral identities also occur in the recovery of density and internal sources for a plate equation \cite{GaoLiuLiu2023}. In quantitative photoacoustics, the diffusion inverse problem uses internal measurements of the deposited energy \cite{BalUhlmann2010,BalRen2011}. Fourier moments also occur in electromagnetic source inversion, where Wang, Song, Guo, Li, and Liu \cite{WangEtAl2019} extract source coefficients from far-field observations at several frequencies. The vertical frequencies used here arise by separation of variables in one elliptic identity.

\section{Preliminaries}
\subsection{Functional setting}\label{sec:functional}
All coefficients and initial states are real. When the spectral parameter is complex, we use the bilinear extensions of the integral identities and trace pairings. Spectral projections are taken with respect to the complex Hilbert space inner product.

\subsubsection{The finite-energy space}
Set
\begin{equation}\label{eq:Dspace}
 \Dspace=\{u\in L^6(\R^3):\nabla u\in L^2(\R^3;\R^3)\},
 \qquad \norm{u}_{D^{1,2}}=\norm{\nabla u}_2.
\end{equation}
At zero frequency the Newtonian potential of a compactly supported $L^2$ source may decay like $|x|^{-1}$. It then has finite Dirichlet energy although it lies outside $L^2(\R^3)$.

\begin{lemma}\label{lem:Dspace}
With the gradient inner product, \eqref{eq:Dspace} is a Hilbert space in which $C_c^\infty(\R^3)$ is dense. Moreover,
\begin{equation}\label{eq:sobolev}
 \norm{u}_6\leq C_S\norm{\nabla u}_2,\qquad
 \norm{u}_{L^2(K)}\leq |K|^{1/3}\norm{u}_6
 \leq C_K\norm{\nabla u}_2
\end{equation}
for every bounded measurable set $K$. In particular, every element of $D^{1,2}$ with bounded support belongs to $H^1(\R^3)$.
\end{lemma}
\begin{proof}
The Sobolev inequality holds on $C_c^\infty(\R^3)$ \cite[Chapter~8]{LiebLoss2001}. For $u\in D^{1,2}$, take a smooth cutoff $\eta_R$ equal to one on $B_R$, supported in $B_{2R}$, and satisfying $|\nabla\eta_R|\leq C/R$. Then
\[
 \nabla(\eta_Ru-u)=(\eta_R-1)\nabla u+u\nabla\eta_R.
\]
The first term tends to zero in $L^2$. On $A_R=B_{2R}\setminus B_R$,
\[
 \norm{u\nabla\eta_R}_2\leq
 \norm{\nabla\eta_R}_{L^3(A_R)}\norm{u}_{L^6(A_R)}\longrightarrow0.
\]
Each $\eta_Ru$ has bounded support and belongs to $H^1(\R^3)$. Mollification thus gives the asserted density, and \eqref{eq:sobolev} follows by approximation and H\"older's inequality on $K$. A sequence that is Cauchy in the gradient norm is therefore Cauchy in $L^6$. The distributional gradient of its $L^6$ limit agrees with the $L^2$ limit of its gradients. This proves completeness. The gradient norm is definite because the only constant in $L^6(\R^3)$ is zero. The local $L^2$ estimate proves the last assertion.
\end{proof}

\subsubsection{Weak solution spaces and boundary traces}
For a bounded Lipschitz domain $U\subset\R^d$ and $V\in L^\infty(U)$ define
\begin{equation}\label{eq:Hspace}
 \HH{V}{U}=\left\{v\in H^1(U):
 \int_U(\nabla v\cdot\nabla\zeta+Vv\zeta)\dd=0
 \ \text{for all }\zeta\in H_0^1(U)\right\}.
\end{equation}
We impose no boundary condition on $v\in\HH{V}{U}$. On a horizontal cross-section we write $\nabla^{\prime}$ for the gradient.

Equip $E(U)=\{u\in H^1(U):\Delta u\in L^2(U)\}$ with its graph norm. For $u\in E(U)$ the weak outward normal trace $\partial_\nu u\in H^{-1/2}(\partial U)$ is defined by
\begin{equation}\label{eq:weak-normal}
 \langle\partial_\nu u,\tr_{\partial U}\Phi\rangle
 =\int_U(\Delta u\,\Phi+\nabla u\cdot\nabla\Phi)\dd,
 \qquad \Phi\in H^1(U).
\end{equation}
The right-hand side vanishes for $\Phi\in H_0^1(U)$, so it depends only on $\tr_{\partial U}\Phi$. The bounded right inverse of the trace map on a Lipschitz domain gives continuity of $\partial_\nu$ in the graph norm \cite{McLean2000}.

\begin{lemma}[Green's second identity]\label{lem:green}
For $u,v\in E(U)$,
\begin{equation}\label{eq:green}
 \int_U(\Delta u\,v-u\Delta v)\dd
 =\langle\partial_\nu u,\tr v\rangle-
 \langle\partial_\nu v,\tr u\rangle.
\end{equation}
\end{lemma}
\begin{proof}
Subtract the two instances of \eqref{eq:weak-normal} obtained by interchanging $u$ and $v$.
\end{proof}

\begin{lemma}[Zero extension]\label{lem:zero-extension}
If $U$ is bounded and Lipschitz, $w\in H^1(\R^d)$, and $w=0$ a.e. on $\R^d\setminus U$, then $w|_U\in H_0^1(U)$.
\end{lemma}
\begin{proof}
The interior and exterior traces of $w$ agree. Since $w$ vanishes in the exterior, its interior trace is zero. The trace kernel on $U$ is $H_0^1(U)$ \cite[Chapter~3]{McLean2000}.
\end{proof}

\subsubsection{Zeros of bounded holomorphic functions}
\begin{lemma}[Half-plane Blaschke condition]\label{lem:blaschke}
Let $H_\sigma=\{z\in\C:\Ree z>\sigma\}$ and let $F\in H^\infty(H_\sigma)$ be nonzero. Its zeros $z_j$, counted with multiplicity, satisfy
\begin{equation}\label{eq:blaschke}
 \sum_j\frac{\Ree z_j-\sigma}{1+|z_j-\sigma|^2}<\infty.
\end{equation}
\end{lemma}
\begin{proof}
Let $\Phi_\sigma$ map $H_\sigma$ onto the unit disk by a Cayley transform. The disk Blaschke condition gives $\sum_j(1-|\Phi_\sigma(z_j)|)<\infty$ \cite[Chapter~II]{Garnett2007}. Each summand is comparable to the corresponding term in \eqref{eq:blaschke}.
\end{proof}

\subsection{Coefficient assumptions and notation for the cylinder}\label{sec:geometry}
In addition to \eqref{eq:geometry}--\eqref{eq:exterior}, we assume throughout that
\begin{equation}\label{eq:bounds}
 0<c_-\leq c_j\leq c_+<\infty,\qquad
 q_j\in L^\infty(\R^3),\ q_j\geq0,\qquad f_j\in L^2(\R^3).
\end{equation}
It follows that $c_+^{-1}\leq a_j\leq c_-^{-1}$ and that $\rho_j\in L^2(\R^3)$ has support in $\overline{\Om}$. The effective sources may change sign unless a sign condition is stated.

For the results involving vertical modes we take
\begin{equation}\label{eq:cylinder}
 \cyl=\omega\times(-L,L),\qquad \overline{\cyl}\Subset\Omega,\qquad \Om=\cyl,
\end{equation}
where $L>0$ and $\omega\subset\R^2$ is a bounded, connected Lipschitz domain. The exterior of the closed cylinder is connected even when $\omega$ has holes, since the regions above and below the end faces communicate around the cylinder. For a function $H$ on $\omega$, let $H^e$ denote its zero extension to $\R^2$ and define
\begin{equation}\label{eq:WL}
 (\WL H)(x',x_3)=H^e(x')\ind_{(-L,L)}(x_3).
\end{equation}
The essential support of $\WL H$ may meet $\partial\cyl$, as permitted by \eqref{eq:exterior}.

\subsubsection{Two independent vertical channels}
For $n\geq1$ define
\begin{equation}\label{eq:modes}
 \kappa_n=\frac{n\pi}{L},\quad \lambda_n=\kappa_n^2,\quad
 \pc n(x_3)=\cos(\kappa_nx_3),\quad
 \ps n(x_3)=\sin(\kappa_nx_3).
\end{equation}
We use $\sigma\in\{\mathrm c,\mathrm s\}$ to distinguish the cosine and sine modes. Both have zero mean and satisfy $(\varphi_n^\sigma)''=-\lambda_n\varphi_n^\sigma$. Their values and derivatives at the end faces are
\begin{equation}\label{eq:cap-modes}
 \begin{aligned}
 \pc n(\pm L)&=(-1)^n,& (\pc n)'(\pm L)&=0,\\
 \ps n(\pm L)&=0,& (\ps n)'(\pm L)&=(-1)^n\kappa_n.
 \end{aligned}
\end{equation}
The constant function and the sine and cosine modes form a complete orthogonal system in $L^2(-L,L)$.

The vertical moments of the effective source difference are
\begin{equation}\label{eq:source-moments}
 S_n^\sigma(x')=\int_{-L}^L(\rho_1-\rho_2)(x',x_3)\varphi_n^\sigma(x_3)\,\mathrm dx_3.
\end{equation}
These moments vanish for every $n\geq1$ in both channels if
\begin{equation}\label{eq:flat-law}
 \rho_j=\rho_b+\WL R_j,
\end{equation}
with $R_j\in L^2(\omega)$ and a common $\rho_b\in L^2(\R^3)$ vanishing outside $\cyl$. The background may vary with $x_3$, while the difference $\rho_1-\rho_2$ is independent of $x_3$ in $\cyl$.

\begin{proposition}\label{prop:flat-characterization}
For two $L^2$ effective sources vanishing outside $\cyl$, the following conditions are equivalent.
\begin{enumerate}
 \item $S_n^{\mathrm c}=S_n^{\mathrm s}=0$ a.e. for every $n\geq1$.
 \item $\rho_1-\rho_2=\WL R$ for some $R\in L^2(\omega)$.
\end{enumerate}
Vanishing of the cosine moments alone is insufficient for (ii).
\end{proposition}
\begin{proof}
For almost every $x'$, Fubini's theorem gives $(\rho_1-\rho_2)(x',\cdot)\in L^2(-L,L)$ and all the vanishing moments in (i) hold simultaneously, since the modes form a countable family. By completeness, this section equals its mean,
\[
 R(x')=\frac1{2L}\int_{-L}^L(\rho_1-\rho_2)(x',t)\,\mathrm dt.
\]
Cauchy--Schwarz gives $R\in L^2(\omega)$. Conversely, the zero mean of each nonconstant mode gives (i) from (ii). For the final assertion, take a source difference of the form $R(x')\Xi(x_3)$ in $\cyl$, where $R\in L^2(\omega)$ is nonzero and $\Xi\in L^\infty(-L,L)$ is odd and nonzero. Every cosine moment vanishes, although the difference varies with $x_3$.
\end{proof}

\begin{remark}\label{rem:separation}
The separated tests used below require the absorption to be independent of $x_3$ in $\cyl$. For an absorption $Q(x')g(x_3)$ with nonconstant $g$, the potential term $Q\psi g\varphi$ generally prevents the reduction to a single horizontal equation. The order argument in Theorem~\ref{thm:ordered-profiles} allows prescribed nonconstant, nonnegative vertical profiles.
\end{remark}

\section{Elliptic identities from the heat trace}
\subsection{The forward problem and temporal analyticity}\label{sec:forward}
\begin{proposition}[Well-posedness]\label{prop:forward}
For every admissible configuration, \eqref{eq:heat} has a unique weak solution $u$ with $u(0)=f$ and
\begin{equation}\label{eq:forward-spaces}
 u\in C([0,\infty);L^2(\R^3))\cap L^2(0,T;H^1(\R^3)),\qquad
 \partial_t(au)\in L^2(0,T;H^{-1}(\R^3))
\end{equation}
for every $T>0$. The weak equation \eqref{eq:weak-heat} holds for almost every $t>0$, and the energy identity \eqref{eq:energy} holds for every $T>0$.
\begin{align}
 \langle\partial_t(au),\phi\rangle+
 \int_{\R^3}(\nabla u\cdot\nabla\phi+qu\phi)\dd&=0,
 \quad \phi\in H^1(\R^3),\label{eq:weak-heat}\\
 \frac12\int_{\R^3}a|u(T)|^2\dd+
 \int_0^T\int_{\R^3}(|\nabla u|^2+q|u|^2)\dd\,\mathrm dt
 &=\frac12\int_{\R^3}a|f|^2\dd.\label{eq:energy}
\end{align}
\end{proposition}
\begin{proof}
On $L^2(\R^3,a\dd)$ consider the form with domain $H^1(\R^3)$ given by
\[
 \mathfrak a[u,v]=\int_{\R^3}(\nabla u\cdot\nabla\overline v+qu\overline v)\dd.
\]
The bounds on $a$ make the weighted and unweighted $L^2$ norms equivalent. Since $q$ is bounded and nonnegative, the form is densely defined, closed, and nonnegative. The associated nonnegative self-adjoint operator $A$ gives the solution $u(t)=e^{-tA}f$ \cite{LionsMagenes1972,Ouhabaz2005}. In the corresponding Gelfand triple, an element $g$ of the weighted $L^2$ space acts on a real test function $\phi$ by $\int ag\phi$. Thus the time derivative in the dual space is $\partial_t(au)$ in \eqref{eq:weak-heat}. The form evolution gives \eqref{eq:forward-spaces} and continuity at $t=0$. Testing with $u$ gives \eqref{eq:energy}. Applied to the difference of two solutions with the same initial data, this identity proves uniqueness.
\end{proof}

\begin{proposition}[An open time interval suffices]\label{prop:analyticity}
The map $t\mapsto\tr_{\partial\Omega}u(t)$ is real analytic from $(0,\infty)$ into $H^{1/2}(\partial\Omega)$. Equality of two observations on any nonempty open interval $I$ implies equality of their traces for every $t>0$.
\end{proposition}
\begin{proof}
Since $A$ is nonnegative and self-adjoint, its semigroup is holomorphic. In particular, near each $t_0>0$ the map $t\mapsto e^{-tA}f$ is analytic with values in $D(A)$ equipped with the graph norm \cite{Lunardi1995,Ouhabaz2005}. For $v\in D(A)$,
\[
 \norm{\nabla v}_2^2\leq\mathfrak a[v,v]
 =(Av,v)_{L^2(a\dd)}\leq\norm{Av}_{L^2(a\dd)}\norm{v}_{L^2(a\dd)},
\]
which gives a continuous embedding $D(A)\hookrightarrow H^1(\R^3)$. Composition with the bounded trace map into $H^{1/2}(\partial\Omega)$ preserves analyticity. Traces that agree almost everywhere on $I$ agree there by continuity. The identity theorem for Banach-valued analytic functions then extends the equality to $(0,\infty)$.
\end{proof}
This continuation uses exact equality of the observations. The argument gives no stability estimate for continuation from noisy data on $I$.

\begin{proposition}[Laplace transform]\label{prop:laplace}
For $k>0$ the Bochner integral
\begin{equation}\label{eq:laplace}
 \widehat u(\cdot,k)=\int_0^\infty e^{-k^2t}u(\cdot,t)\,\mathrm dt
\end{equation}
converges in $H^1(\R^3)$ and solves
\begin{equation}\label{eq:elliptic}
 \int_{\R^3}\bigl(\nabla\widehat u\cdot\nabla\phi+(q+k^2a)\widehat u\phi\bigr)\dd
 =\int_{\Om}\rho\phi\dd,\quad \phi\in H^1(\R^3).
\end{equation}
If $\Lambda_1^I=\Lambda_2^I$, then the transformed Dirichlet traces agree for every $k>0$.
\end{proposition}
\begin{proof}
By \eqref{eq:energy}, $\sup_{t\geq0}\norm{u(t)}_2<\infty$ and $\int_0^\infty\norm{\nabla u(t)}_2^2\,\mathrm dt<\infty$. The first bound gives convergence of \eqref{eq:laplace} in $L^2$. The gradient is integrable with the same weight since
\[
 \int_0^\infty e^{-k^2t}\norm{\nabla u(t)}_2\,\mathrm dt
 \leq(2k^2)^{-1/2}
 \left(\int_0^\infty\norm{\nabla u(t)}_2^2\,\mathrm dt\right)^{1/2}.
\]
Integrating \eqref{eq:weak-heat} against $e^{-k^2t}$ and integrating the time derivative by parts gives \eqref{eq:elliptic}. The uniform $L^2$ bound makes the terminal term vanish, and $au(0)=af=\rho$ gives the right-hand side. Under equality of the observations, Proposition~\ref{prop:analyticity} gives equality of the traces on $(0,\infty)$. The bounded trace operator commutes with the Bochner integral, which gives equality of the transformed traces.
\end{proof}

\subsection{Localization of the positive-frequency identities}\label{sec:localization}
The transformed equations have the same constant coefficients in the exterior of $\overline{\Om}$. We use exterior Dirichlet uniqueness and analyticity there to localize their difference.

\begin{lemma}[Exterior uniqueness]\label{lem:exterior}
Let $D_\infty$ be the unbounded component of $\R^3\setminus\overline\Omega$. If $k>0$, $w\in H^1(D_\infty)$, $(-\Delta+k^2)w=0$, and $\tr_{\partial D_\infty}w=0$, then $w=0$.
\end{lemma}
\begin{proof}
Take a smooth cutoff $\eta_R$ equal to one on $B_R$, supported in $B_{2R}$, with $|\nabla\eta_R|\leq C/R$. Since $w$ has zero trace, $\eta_R^2 w$ is an admissible test function. Estimating the cross term by Cauchy--Schwarz gives
\[
 \int_{D_\infty}\eta_R^2(|\nabla w|^2+k^2|w|^2)\dd
 \leq\frac C{R^2}\int_{D_\infty\cap(B_{2R}\setminus B_R)}|w|^2\dd.
\]
Since $w\in L^2(D_\infty)$, the right-hand side tends to zero as $R\to\infty$. The energy of $w$ on each bounded subset of $D_\infty$ is therefore zero.
\end{proof}
\begin{lemma}\label{lem:known-ucp}
Let $k\geq0$ and let $G$ be connected and open. A weak solution of $(-\Delta+k^2)w=0$ in $G$ that vanishes on a nonempty open subset of $G$ vanishes throughout $G$.
\end{lemma}
\begin{proof}
Analytic regularity for this constant-coefficient elliptic equation gives a real-analytic representative of $w$. The conclusion follows from the identity theorem.
\end{proof}

\begin{theorem}[Localized fixed-frequency identity]\label{thm:fixed}
Assume $\Lambda_1^I=\Lambda_2^I$. For every $k>0$ put
\begin{equation}\label{eq:Fk}
 F_k=\rho_1-\rho_2-(q_1-q_2)\widehat u_2(\cdot,k)
       -k^2(a_1-a_2)\widehat u_2(\cdot,k).
\end{equation}
Then $F_k$ belongs to $L^2(\R^3)$, vanishes almost everywhere outside $\Om$, and satisfies
\begin{equation}\label{eq:fixed-identity}
 \int_{\Om}F_kv\dd=0\quad\text{for every }v\in\HH{q_1+k^2a_1}{\Om}.
\end{equation}
\end{theorem}
\begin{proof}
The bounds on the coefficients and $\widehat u_2\in H^1(\R^3)$ give $F_k\in L^2(\R^3)$. Its support property follows from \eqref{eq:exterior}. Set $w_k=\widehat u_1-\widehat u_2$. Subtracting the two equations in \eqref{eq:elliptic} and using equality of the transformed traces gives
\[
 (-\Delta+q_1+k^2a_1)w_k=F_k\quad\text{in }\mathcal D'(\R^3),
 \qquad \tr_{\partial\Omega}w_k=0.
\]
Since $\partial D_\infty\subset\partial\Omega$, the trace of $w_k$ on $\partial D_\infty$ vanishes. Lemma~\ref{lem:exterior} gives $w_k=0$ in $D_\infty$. Since $D_\infty\subset G_\star$ and $(-\Delta+k^2)w_k=0$ in the connected set $G_\star$, Lemma~\ref{lem:known-ucp} gives $w_k=0$ throughout $G_\star$. The Lipschitz boundary $\partial\Om$ has zero volume, so $w_k=0$ a.e. outside $\Om$. Lemma~\ref{lem:zero-extension} yields $w_k|_{\Om}\in H_0^1(\Om)$. Moreover,
\[
 \Delta w_k=(q_1+k^2a_1)w_k-F_k\in L^2(\Om),
\]
so the weak normal trace is defined.

For $\Phi\in H^1(\Om)$ choose an extension $\widetilde\Phi\in H^1(\R^3)$ and use it to test the global difference equation. Both $w_k$ and its weak gradient vanish a.e. outside $\Om$, so
\[
 \int_{\Om}\bigl[\nabla w_k\cdot\nabla\Phi+
 (q_1+k^2a_1)w_k\Phi-F_k\Phi\bigr]\dd=0.
\]
By \eqref{eq:weak-normal}, this gives $\partial_\nu w_k=0$. Now take $\Phi=v$ and use $w_k|_{\Om}\in H_0^1(\Om)$ as a test function in the equation for $v$. The gradient and potential terms cancel on subtraction, giving \eqref{eq:fixed-identity}.
\end{proof}

\subsection{The zero-frequency limit}\label{sec:zero}
\begin{lemma}\label{lem:zero-solution}
Let $q\in L^\infty(\R^3)$ and $\rho\in L^2(\R^3)$ have compact support, and suppose $q\geq0$. There is a unique $U_0\in\Dspace$ satisfying
\begin{equation}\label{eq:zero-pde}
 (-\Delta+q)U_0=\rho\quad\text{in }\mathcal D'(\R^3).
\end{equation}
\end{lemma}
\begin{proof}
The form $B_q(u,v)=\int(\nabla u\cdot\nabla v+quv)$ is bounded on $D^{1,2}$ by \eqref{eq:sobolev} on the support of $q$. It is coercive because $q\geq0$. The same estimate on the support of $\rho$ shows that $v\mapsto\int\rho v$ is bounded. The Lax--Milgram theorem gives a unique variational solution, and density of $C_c^\infty$ identifies it with the finite-energy distributional solution.
\end{proof}

\begin{lemma}\label{lem:low-frequency}
As $k\downarrow0$,
\begin{equation}\label{eq:low-convergence}
 \widehat u_j(\cdot,k)\rightharpoonup U_{0,j}\text{ in }D^{1,2},\qquad
 \widehat u_j(\cdot,k)\longrightarrow U_{0,j}\text{ in }L^2_{\mathrm{loc}}(\R^3).
\end{equation}
There is a constant $C$ independent of $k$ such that $\norm{\nabla\widehat u_j(\cdot,k)}_2+k\norm{\widehat u_j(\cdot,k)}_2\leq C$ for every $k>0$.
\end{lemma}
\begin{proof}
Testing \eqref{eq:elliptic} by $\widehat u_j$ and using Sobolev's inequality yields
\[
 \norm{\nabla\widehat u_j}_2^2+k^2c_+^{-1}\norm{\widehat u_j}_2^2
 \leq\norm{\rho_j}_{6/5}\norm{\widehat u_j}_6
 \leq C\norm{\nabla\widehat u_j}_2.
\]
Since $\rho_j$ is in $L^2$ and has compact support, $\norm{\rho_j}_{6/5}$ is finite and the estimate is uniform in $k>0$. Given any sequence $k\downarrow0$, weak compactness in $D^{1,2}$ and Rellich compactness on bounded balls give a subsequence converging weakly in $D^{1,2}$ and strongly in $L^2_{\mathrm{loc}}$ to the same limit. For $\phi\in C_c^\infty(\R^3)$,
\[
 \left|k^2\int a_j\widehat u_j\phi\dd\right|
 \leq Ck\norm\phi_2\longrightarrow0.
\]
Weak convergence of the gradients and local strong $L^2$ convergence allow passage to the limit in the remaining terms of \eqref{eq:elliptic}. The limit solves \eqref{eq:zero-pde} and hence equals $U_{0,j}$ by Lemma~\ref{lem:zero-solution}. Since this holds along a subsequence of every sequence $k\downarrow0$, \eqref{eq:low-convergence} follows.
\end{proof}

\begin{theorem}[Localized zero-frequency identity]\label{thm:zero}
If $\Lambda_1^I=\Lambda_2^I$, then
\begin{equation}\label{eq:zero-identity}
 \int_{\Om}\bigl[\rho_1-\rho_2-(q_1-q_2)U_{0,2}\bigr]v\dd=0,
 \qquad v\in\HH{q_1}{\Om}.
\end{equation}
\end{theorem}
\begin{proof}
Set $W_0=U_{0,1}-U_{0,2}$ and $F_0=\rho_1-\rho_2-(q_1-q_2)U_{0,2}$. Then $(-\Delta+q_1)W_0=F_0$ in $\R^3$. By the proof of Theorem~\ref{thm:fixed}, $\widehat u_1(\cdot,k)-\widehat u_2(\cdot,k)$ vanishes in $G_\star$ for every $k>0$. The local $L^2$ convergence in \eqref{eq:low-convergence} gives $W_0=0$ in $G_\star$ and hence a.e. outside $\Om$, since $\partial\Om$ has zero volume. Lemmas~\ref{lem:Dspace} and~\ref{lem:zero-extension} now give $W_0\in H^1(\R^3)$ and $W_0|_{\Om}\in H_0^1(\Om)$. Also $\Delta W_0=q_1 W_0-F_0\in L^2(\Om)$. Testing the global equation against extensions of functions in $H^1(\Om)$ gives $\partial_\nu W_0=0$ by \eqref{eq:weak-normal}. Taking an extension of $v$ and subtracting the homogeneous equation for $v$ tested against $W_0|_{\Om}$ gives \eqref{eq:zero-identity}.
\end{proof}

\subsection{The source--absorption coupling}\label{sec:coupling}
The zero-frequency field depends on $(q,\rho)$ through $(-\Delta+q)U_0=\rho$. Its formal first variation is
\begin{equation}\label{eq:linearized-zero}
 (-\Delta+q)\delta U_0=\delta\rho-\delta q\,U_0.
\end{equation}
If $\delta\rho=\delta q\,U_0$, uniqueness of the finite-energy solution gives $\delta U_0=0$. For two configurations the corresponding exact source term in the equation for $U_{0,1}-U_{0,2}$ is
\begin{equation}\label{eq:coupled-expression}
 \rho_1-\rho_2-(q_1-q_2)U_{0,2}.
\end{equation}
At positive frequency \eqref{eq:Fk} involves $\widehat u_2(\cdot,k)$ in place of $U_{0,2}$ and contains the additional term $-k^2(a_1-a_2)\widehat u_2(\cdot,k)$.

\section{Ordered simultaneous uniqueness}\label{sec:ordering}
We interpret inequalities between coefficients almost everywhere. A difference has a fixed sign if it is nonnegative almost everywhere or nonpositive almost everywhere.

\begin{lemma}[Positive elliptic fields]\label{lem:positive}
Let $h\in L^2(\R^3)$ have bounded support and suppose that $h\geq0$ and $h\not\equiv0$.
\begin{enumerate}
 \item If $V\in L^\infty(\R^3)$ is nonnegative and compactly supported, the finite-energy solution of $(-\Delta+V)U=h$ has a locally H\"older continuous representative that is strictly positive throughout $\R^3$.
 \item If $V\in L^\infty(\R^3)$ and $V\geq v_0>0$, the unique $H^1(\R^3)$ solution of the same equation has a locally H\"older continuous representative that is strictly positive throughout $\R^3$.
 \item Let $G\subset\R^d$, $d\geq2$, be a bounded, connected Lipschitz domain and let $W\in L^\infty(G)$ be nonnegative. There is a unique $p\in\HH{W}{G}$ with boundary trace one, and $p>0$ a.e. in $G$.
\end{enumerate}
\end{lemma}
\begin{proof}
In (i), the negative part $U^-=\max\{-U,0\}$ belongs to $D^{1,2}$. By density and the local estimate in \eqref{eq:sobolev}, we may test the equation with $-U^-$ to obtain
\[
 \int_{\R^3}(|\nabla U^-|^2+V|U^-|^2)\dd
 =-\int_{\R^3}hU^-\dd\leq0.
\]
Hence $U\geq0$. Since $-\Delta U=h-VU\in L^2_{\mathrm{loc}}$, interior elliptic regularity gives $U\in H^2_{\mathrm{loc}}(\R^3)$. Sobolev embedding gives a locally H\"older continuous representative. This representative is a nonnegative supersolution of $(-\Delta+V)U\geq0$. By the weak Harnack inequality it is either strictly positive or identically zero on $\R^3$ \cite{GilbargTrudinger2001}. The latter would force $h=0$.

In (ii), the lower bound on $V$ gives coercivity on $H^1(\R^3)$ and hence existence and uniqueness. The negative-part test, interior regularity, and weak Harnack inequality apply as in (i). For (iii), write $p=1+w$ and solve for $w\in H_0^1(G)$ by the Lax--Milgram theorem. The negative part of $p$ has zero trace, so testing with $-p^-$ gives $p\geq0$. The trace one excludes $p\equiv0$, and the weak Harnack inequality on the connected domain gives $p>0$ a.e. in $G$.
\end{proof}

\begin{theorem}[Ordered simultaneous uniqueness]\label{thm:ordered}
Let two configurations satisfy the standing assumptions, with $\rho_j\geq0$ and $\rho_j\not\equiv0$ for $j=1,2$. Suppose the effective sources and absorptions satisfy one of the two orders
\begin{equation}\label{eq:opposite-order}
 \rho_1\geq\rho_2,\quad q_1\leq q_2,
 \qquad\text{or}\qquad
 \rho_1\leq\rho_2,\quad q_1\geq q_2.
\end{equation}
Assume also that $a_1-a_2$ has a fixed sign. If $\Lambda_1^I=\Lambda_2^I$, then
\[
 q_1=q_2,\qquad \rho_1=\rho_2,\qquad a_1=a_2,
 \qquad c_1=c_2,\qquad f_1=f_2
 \quad\text{a.e. in }\R^3.
\]
\end{theorem}
\begin{proof}
Suppose first that $\rho_1\geq\rho_2$ and $q_1\leq q_2$. Lemma~\ref{lem:positive} gives $U_{0,2}>0$ and a positive test function $p_0\in\HH{q_1}{\Om}$ with trace one. Taking $v=p_0$ in \eqref{eq:zero-identity} gives
\[
 0=\int_{\Om}\bigl[(\rho_1-\rho_2)+(q_2-q_1)U_{0,2}\bigr]p_0\dd.
\]
Both summands in brackets are nonnegative. Since $p_0$ and $U_{0,2}$ are positive, the vanishing integral gives $\rho_1=\rho_2$ and $q_1=q_2$ a.e. in $\Om$. For the reverse ordering the same argument applies after multiplication by $-1$.

Fix $k>0$. Since $\rho_2\geq0$ is nonzero and $q_2+k^2a_2\geq k^2c_+^{-1}>0$, Lemma~\ref{lem:positive} gives $\widehat u_2(\cdot,k)>0$. The same lemma gives a positive $p_k\in\HH{q_1+k^2a_1}{\Om}$ with trace one. Taking $v=p_k$ in \eqref{eq:fixed-identity} and using equality of $\rho_j$ and $q_j$ yields
\[
 0=-k^2\int_{\Om}(a_1-a_2)\widehat u_2p_k\dd.
\]
The fixed sign of $a_1-a_2$ and positivity of $\widehat u_2p_k$ imply $a_1=a_2$ a.e. in $\Om$. All three equalities extend to $\R^3$ by \eqref{eq:exterior}. The identities $c=a^{-1}$ and $f=\rho/a$ give the remaining conclusions.
\end{proof}

\begin{theorem}[Prescribed common contrast profiles]\label{thm:ordered-profiles}
Let $\cyl$ be as in \eqref{eq:cylinder}. Fix common backgrounds $q_b,a_b\in L^\infty(\R^3)$ and $\rho_b\in L^2(\R^3)$ such that $q_b=\rho_b=0$ and $a_b=1$ outside $\cyl$. Let $g_q,g_\rho,g_a\in L^\infty(-L,L)$ be prescribed nonnegative functions, extended by zero. Consider the configurations
\begin{equation}\label{eq:common-profiles}
 \begin{aligned}
 q_j(x',x_3)&=q_b(x',x_3)+Q_j^e(x')g_q(x_3),\\
 \rho_j(x',x_3)&=\rho_b(x',x_3)+R_j^e(x')g_\rho(x_3),\\
 a_j(x',x_3)&=a_b(x',x_3)+(A_j^{\mathrm{cap}})^e(x')g_a(x_3),
 \end{aligned}
\end{equation}
where $Q_j,A_j^{\mathrm{cap}}\in L^\infty(\omega)$ and $R_j\in L^2(\omega)$. Assume the standing bounds and suppose that each $\rho_j$ is nonnegative and nonzero. Suppose also that $R_1\geq R_2$ and $Q_1\leq Q_2$, or that both inequalities are reversed, and that $A_1^{\mathrm{cap}}-A_2^{\mathrm{cap}}$ has a fixed sign. Equal observations then imply $q_1=q_2$, $\rho_1=\rho_2$, $a_1=a_2$, $c_1=c_2$, and $f_1=f_2$. Each pair of horizontal factors agrees whenever the corresponding prescribed vertical profile is nonzero in $L^2(-L,L)$.
\end{theorem}
\begin{proof}
Subtracting the two configurations eliminates the common backgrounds. Since the prescribed vertical profiles are nonnegative, the full differences satisfy the order and sign assumptions of Theorem~\ref{thm:ordered}. This proves the equalities for the coefficients and the initial states. For the horizontal absorption factor, Fubini's theorem gives
\[
 0=\norm{q_1-q_2}_{L^2(\cyl)}^2
 =\norm{Q_1-Q_2}_{L^2(\omega)}^2\norm{g_q}_{L^2(-L,L)}^2.
\]
Thus $g_q\not\equiv0$ implies $Q_1=Q_2$. The same product formula with $g_\rho$ or $g_a$ gives the assertion for the other horizontal factors.
\end{proof}

\begin{remark}\label{rem:prescribed-profiles}
The common backgrounds in \eqref{eq:common-profiles} may depend on all three variables. To obtain equality of the three-dimensional coefficients, the order argument uses only that the vertical profiles are common to the pair and nonnegative. Their numerical values need not be known for this comparison. To identify an individual horizontal factor, the corresponding common profile must be nonzero. If the two profiles are allowed to differ, the rescaling $Qg_q=(tQ)(t^{-1}g_q)$, $t>0$, leaves the coefficient unchanged.
\end{remark}

\section{Scalar contrasts in a cylinder}
\subsection{Exact cylindrical modes and scalar absorption recovery}\label{sec:scalar}
Let $\Om=\cyl$. Fix a horizontal background $Q_b\in L^\infty(\omega)$, an absorption profile $\Theta_q\in L^\infty(\omega)$, and a common effective-source background $\rho_b\in L^2(\R^3)$ that vanishes outside $\cyl$. We consider the model
\begin{equation}\label{eq:scalar-model}
 q_j=\WL Q_j,\qquad Q_j=Q_b+\eta_j\Theta_q,\qquad
 \rho_j=\rho_b+\WL R_j,
 \quad \eta_j\in\R,\ R_j\in L^2(\omega).
\end{equation}
The amplitudes $\eta_j$ satisfy $Q_j\geq0$. The admissible time coefficients $a_1$ and $a_2$ may differ.

\begin{lemma}[Separated weak tests]\label{lem:separated}
Let $\mu\in\R$ and let $\varphi\in H^2(-L,L)$ satisfy $\varphi''=\mu\varphi$. For every $\psi\in\HH{Q_1-\mu}{\omega}$, the product $v(x',x_3)=\psi(x')\varphi(x_3)$ belongs to $\HH{q_1}{\cyl}$.
\end{lemma}
\begin{proof}
Given $\Phi\in C_c^\infty(\cyl)$, take $\zeta(x')=\int_{-L}^L\varphi\Phi\,\mathrm dx_3\in H_0^1(\omega)$ as a test in the weak equation for $\psi$. This gives
\[
 \int_{\cyl}(\varphi\nabla'\psi\cdot\nabla'\Phi+Q_1\psi\varphi\Phi)\dd
 =\mu\int_{\cyl}\psi\varphi\Phi\dd.
\]
Integration by parts in $x_3$ gives $\int_{\cyl}\psi\varphi'\partial_3\Phi\dd=-\mu\int_{\cyl}\psi\varphi\Phi\dd$. Adding the two identities yields the weak equation for $v$. Density extends it to every $\Phi\in H_0^1(\cyl)$.
\end{proof}

\begin{remark}\label{rem:no-cap-bc}
Since $\Phi$ has compact support in $\cyl$, the endpoint values of $\varphi$ and $\varphi'$ are unrestricted. In particular, both modes in \eqref{eq:modes} give admissible tests. In Section~\ref{sec:caps}, integration against the reference field over the full slab gives boundary terms at both caps.
\end{remark}

For a vertical factor $\varphi$ as in Lemma~\ref{lem:separated}, write
\begin{equation}\label{eq:bM}
 b_\varphi=\int_{-L}^L\varphi(x_3)\,\mathrm dx_3,\qquad
 M_\varphi(x')=\int_{-L}^LU_{0,2}(x',x_3)\varphi(x_3)\,\mathrm dx_3.
\end{equation}
The Cauchy--Schwarz inequality gives $M_\varphi\in L^2(\omega)$.

\begin{theorem}[Scalar absorption and effective source]\label{thm:scalar}
Under \eqref{eq:scalar-model}, equality of the passive traces implies
\begin{equation}\label{eq:scalar-identity}
 b_\varphi\int_\omega(R_1-R_2)\psi\dxp
 -(\eta_1-\eta_2)\int_\omega\Theta_qM_\varphi\psi\dxp=0
\end{equation}
for every $(\mu,\varphi,\psi)$ satisfying Lemma~\ref{lem:separated}. If one such triple satisfies
\begin{equation}\label{eq:scalar-nondegenerate}
 b_\varphi=0,\qquad \int_\omega\Theta_qM_\varphi\psi\dxp\neq0,
\end{equation}
then $\eta_1=\eta_2$ and $q_1=q_2$. If, in addition, $R_1-R_2$ has a fixed sign, then $R_1=R_2$ and $\rho_1=\rho_2$. Both conclusions hold for arbitrary admissible time coefficients.
\end{theorem}
\begin{proof}
Substituting $v=\psi\varphi$ into \eqref{eq:zero-identity} and integrating first in $x_3$ gives \eqref{eq:scalar-identity} by \eqref{eq:scalar-model}. Under \eqref{eq:scalar-nondegenerate}, the source term vanishes and the coefficient of $\eta_1-\eta_2$ is nonzero. Hence $\eta_1=\eta_2$ and $q_1=q_2$. Now take $\varphi\equiv1$, $\mu=0$, and the positive solution $\psi_0\in\HH{Q_1}{\omega}$ with boundary trace one. Equation~\eqref{eq:scalar-identity} reduces to
\[
 2L\int_\omega(R_1-R_2)\psi_0\dxp=0.
\]
If $R_1-R_2$ has a fixed sign, positivity of $\psi_0$ gives $R_1=R_2$ almost everywhere. The source law in \eqref{eq:scalar-model} then gives $\rho_1=\rho_2$.
\end{proof}

\begin{corollary}[A sign criterion]\label{cor:scalar-sign}
Fix a channel $(n,\sigma)$ and let $\psi_n\in\HH{Q_1+\lambda_n}{\omega}$ have boundary trace one. If $\Theta_q M_{\varphi_n^\sigma}$ has a fixed sign on $\omega$ and is not identically zero there, then \eqref{eq:scalar-nondegenerate} holds with $\varphi=\varphi_n^\sigma$ and $\psi=\psi_n$.
\end{corollary}
\begin{proof}
Each mode in \eqref{eq:modes} has zero mean. By Lemma~\ref{lem:positive}, $\psi_n$ is positive. The product $\Theta_q M_{\varphi_n^\sigma}\psi_n$ therefore has a fixed sign on $\omega$ and is nonzero on a set of positive measure, so its integral is nonzero.
\end{proof}
Section~\ref{sec:caps} gives conditions on the reference coefficients under which the modal weight has a prescribed sign.

\subsection{A one-parameter time coefficient}\label{sec:capacity}
Suppose that the two configurations have the same absorption $q$ and effective source $\rho$. Let $a_b,\theta_c\in L^\infty(\R^3)$ be known, with $\theta_c=0$ outside $\cyl$, and assume
\begin{equation}\label{eq:a-model}
 a_j=a_b+\beta_j\theta_c,\qquad \beta_j\in\R,
\end{equation}
where $a_j$ satisfies the standing bounds and agrees with the exterior background. The profile $\theta_c$ may change sign.

\begin{lemma}[Small-frequency perturbation of a test]\label{lem:test-family}
For every $v_0\in\HH q{\cyl}$ and $k>0$, there is a unique $r_k\in H_0^1(\cyl)$ satisfying
\begin{equation}\label{eq:test-correction}
 \int_{\cyl}\bigl[\nabla r_k\cdot\nabla\zeta+(q+k^2a_1)r_k\zeta\bigr]\dd
 =-k^2\int_{\cyl}a_1v_0\zeta\dd
\end{equation}
for every $\zeta\in H_0^1(\cyl)$. Then $v_k=v_0+r_k\in\HH{q+k^2a_1}{\cyl}$ and
\begin{equation}\label{eq:test-estimate}
 \norm{v_k-v_0}_{H^1(\cyl)}\leq Ck^2\norm{v_0}_{L^2(\cyl)}.
\end{equation}
\end{lemma}
\begin{proof}
Since $q\geq0$ and $a_1>0$, Poincar\'e's inequality gives coercivity on $H_0^1(\cyl)$ with a constant independent of $k$. The Lax--Milgram theorem gives $r_k$, and testing \eqref{eq:test-correction} with $r_k$ yields \eqref{eq:test-estimate}. The weak equations for $v_0$ and $r_k$ together give the homogeneous equation for $v_k$.
\end{proof}

\begin{theorem}[Recovery of the amplitude in the time coefficient]\label{thm:capacity}
Assume $q_1=q_2=q$, $\rho_1=\rho_2=\rho$, and \eqref{eq:a-model}. Let $U_0$ denote the common zero-frequency field. Suppose $\Lambda_1^I=\Lambda_2^I$ and that some $v_0\in\HH q{\cyl}$ satisfies
\begin{equation}\label{eq:capacity-nondegenerate}
 \int_{\cyl}\theta_cU_0v_0\dd\neq0.
\end{equation}
Then $\beta_1=\beta_2$, and consequently $a_1=a_2$, $c_1=c_2$, and $f_1=f_2$.
\end{theorem}
\begin{proof}
For the test $v_k$ in Lemma~\ref{lem:test-family}, the fixed-frequency identity \eqref{eq:fixed-identity} reduces to
\[
 0=-k^2(\beta_1-\beta_2)\int_{\cyl}\theta_c\widehat u_2(\cdot,k)v_k\dd.
\]
Divide by $-k^2$ and let $k\downarrow0$. Lemmas~\ref{lem:low-frequency} and \ref{lem:test-family} give strong convergence of $\widehat u_2(\cdot,k)$ to $U_0$ and of $v_k$ to $v_0$ in $L^2(\cyl)$. Since $\theta_c$ is bounded, the integral converges to the nonzero moment in \eqref{eq:capacity-nondegenerate}. Thus $\beta_1=\beta_2$ and $a_1=a_2$. The remaining equalities follow from $c=a^{-1}$ and $f=\rho/a$.
\end{proof}

\begin{corollary}\label{cor:capacity-positive}
If $\rho\geq0$, $\rho\not\equiv0$, $\theta_c\geq0$, and $|\{\theta_c>0\}|>0$, then \eqref{eq:capacity-nondegenerate} holds for the solution $v_0$ of $(-\Delta+q)v_0=0$ in $\cyl$ with boundary trace one.
\end{corollary}
\begin{proof}
Lemma~\ref{lem:positive} gives $U_0>0$ and $v_0>0$. Hence $\theta_cU_0v_0$ is nonnegative and is positive on $\{\theta_c>0\}$.
\end{proof}

\section{Horizontal profiles and finite-dimensional observability}\label{sec:profiles}
Let $D=\omega$ or let $D$ be a nonempty bounded Lipschitz subdomain with $\overline D\Subset\omega$. Consider absorptions of the form
\begin{equation}\label{eq:profile-model}
 q_j=\WL Q_j,\qquad Q_j=Q_b+\Theta_j\geq0,
 \qquad Q_b,\Theta_j\in L^\infty(\omega;\R),
\end{equation}
where $Q_b$ is fixed and the two profiles agree outside $D$,
\begin{equation}\label{eq:local-profile}
 \Theta_1=\Theta_2\quad\text{a.e. on }\omega\setminus D.
\end{equation}
Both the effective sources and the time coefficients may differ. For each channel, the zero-frequency field of the second configuration defines the weight
\begin{equation}\label{eq:modal-weight}
 M_n^\sigma(x')=\int_{-L}^LU_{0,2}(x',x_3)\varphi_n^\sigma(x_3)\,\mathrm dx_3.
\end{equation}
These weights and the source moments $S_n^\sigma$ in \eqref{eq:source-moments} belong to $L^2(\omega)$.

\begin{proposition}[Sine and cosine identities]\label{prop:modal}
Equal passive traces imply
\begin{equation}\label{eq:modal-identity}
 \int_\omega S_n^\sigma\psi\dxp
 -\int_D(\Theta_1-\Theta_2)M_n^\sigma\psi\dxp=0,
 \qquad\psi\in\HH{Q_1+\lambda_n}{\omega},
\end{equation}
for every $n\geq1$ and $\sigma\in\{\mathrm c,\mathrm s\}$. In particular, if $S_n^\sigma=0$, then
\begin{equation}\label{eq:cancelled-modal}
 \int_D(\Theta_1-\Theta_2)M_n^\sigma\psi\dxp=0
 \quad\text{for every }\psi\in\HH{Q_1+\lambda_n}{\omega}.
\end{equation}
\end{proposition}
\begin{proof}
Both vertical modes satisfy the equation in Lemma~\ref{lem:separated} with $\mu=-\lambda_n$. We may therefore take $v=\psi\varphi_n^\sigma$ in \eqref{eq:zero-identity}. Integration in $x_3$ gives the moments $S_n^\sigma$ and $M_n^\sigma$, and \eqref{eq:local-profile} restricts the absorption integral to $D$.
\end{proof}
By Proposition~\ref{prop:flat-characterization}, a vertically constant source difference cancels the source moments in both channels for every $n$. To use \eqref{eq:cancelled-modal} for one choice of $(n,\sigma)$, only the corresponding moment $S_n^\sigma$ needs to vanish.

\subsection{The limitation of one channel}
\begin{proposition}[A single-channel annihilator]\label{prop:annihilator}
Fix $(n,\sigma)$. Suppose $D_0\Subset D$ is nonempty and open and $|M_n^\sigma|\geq\varepsilon_n>0$ almost everywhere on $D_0$. For a nonzero real $\xi\in C_c^\infty(D_0)$, define
\[
 g_n=(-\Delta'+Q_1+\lambda_n)\xi,\qquad
 \delta\Theta_n=(M_n^\sigma)^{-1}g_n\ \text{on }D_0,
\]
and extend $\delta\Theta_n$ by zero. Then $\delta\Theta_n\in L^\infty(D)\cap L^2(D)$ is nonzero and satisfies
\begin{equation}\label{eq:annihilator}
 \int_D\delta\Theta_nM_n^\sigma\psi\dxp=0
 \quad\text{for every }\psi\in\HH{Q_1+\lambda_n}{\omega}.
\end{equation}
\end{proposition}
\begin{proof}
The lower bound for $|M_n^\sigma|$ on $D_0$ and the boundedness of $g_n$ give $\delta\Theta_n\in L^\infty(D)\cap L^2(D)$. If $g_n=0$, testing the equation for $\xi$ with $\xi$ gives
\[
 \int_\omega\bigl(|\nabla'\xi|^2+(Q_1+\lambda_n)|\xi|^2\bigr)\dxp=0.
\]
This contradicts $Q_1\geq0$, $\lambda_n>0$, and $\xi\neq0$. Thus $\delta\Theta_n$ is nonzero. Testing the weak equation for $\psi$ with $\xi$ gives $\int_\omega g_n\psi\dxp=0$, which is \eqref{eq:annihilator}.
\end{proof}
For fixed $Q_1$ and $M_n^\sigma$, the profile $\delta\Theta_n$ in \eqref{eq:annihilator} belongs to the kernel of the single modal test. A change in the absorption in the heat equation also changes the comparison problem, so the construction alone gives no pair of distinct absorptions with identical temperature traces. If the profile difference has a fixed sign, even a single modal identity may suffice.

\begin{proposition}[One-channel sign recovery]\label{prop:one-sign}
Suppose $\Lambda_1^I=\Lambda_2^I$ and $S_n^\sigma=0$ for some $(n,\sigma)$. If $M_n^\sigma$ has a fixed sign and is nonzero almost everywhere on $D$, and $\Theta_1-\Theta_2$ has a fixed sign on $D$, then $\Theta_1=\Theta_2$ almost everywhere on $\omega$.
\end{proposition}
\begin{proof}
Let $\psi_n\in\HH{Q_1+\lambda_n}{\omega}$ be the positive solution with boundary trace one. The integrand in \eqref{eq:cancelled-modal} has a fixed sign, so it vanishes almost everywhere on $D$. Since $\psi_n>0$ and $M_n^\sigma$ is nonzero almost everywhere there, $\Theta_1=\Theta_2$ on $D$. The equality on $\omega\setminus D$ follows from \eqref{eq:local-profile}.
\end{proof}
Theorem~\ref{thm:cap-asymptotics} and the sign criteria in Section~\ref{sec:caps} give sufficient conditions on the reference source and absorption for the required sign of $M_n^\sigma$. For differences in a prescribed finite-dimensional space, a rank condition also allows directions that change sign.

\subsection{A joint source--profile matrix}
Let
\begin{equation}\label{eq:model-spaces}
 X_\rho=\Span\{\zeta_1,\ldots,\zeta_P\}\subset L^2(\cyl),\qquad
 X_q=\Span\{\chi_1,\ldots,\chi_N\}\subset L^\infty(D)
\end{equation}
be real finite-dimensional spaces with the indicated bases fixed and known. The functions $\zeta_m$ describe differences of effective sources. Denote their vertical moments by
\begin{equation}\label{eq:basis-moments}
 s_{n,m}^\sigma(x')=\int_{-L}^L\zeta_m(x',x_3)\varphi_n^\sigma(x_3)\,\mathrm dx_3.
\end{equation}
For real $\phi\in H^{1/2}(\partial\omega)$, let $\psi_{n,\phi}\in H^1(\omega)$ be the unique solution of
\begin{equation}\label{eq:poisson-test}
 (-\Delta'+Q_1+\lambda_n)\psi_{n,\phi}=0,\qquad
 \tr_{\partial\omega}\psi_{n,\phi}=\phi.
\end{equation}
A lifting of $\phi$ and coercivity on $H_0^1(\omega)$ give existence and uniqueness.

Choose $K$ triples $(n_r,\sigma_r,\phi_r)$, $1\leq r\leq K$, and write $\psi_r=\psi_{n_r,\phi_r}$. Define the real $K\times(P+N)$ matrix $G$ by
\begin{equation}\label{eq:matrix}
 \begin{aligned}
 G_{r,m}&=\int_\omega s_{n_r,m}^{\sigma_r}\psi_r\dxp,
 &&1\leq m\leq P,\\
 G_{r,P+\ell}&=-\int_D\chi_\ell M_{n_r}^{\sigma_r}\psi_r\dxp,
 &&1\leq\ell\leq N.
 \end{aligned}
\end{equation}
The boundary values $\phi_r$ can be chosen freely in the auxiliary Dirichlet problems \eqref{eq:poisson-test}. Each row corresponds to a test of the integral identity obtained from equality of the two temperature traces. In particular, the sine and cosine rows for a given $n$ and $\phi$ use the same horizontal solution $\psi_{n,\phi}$.

\begin{theorem}[Finite-dimensional joint recovery]\label{thm:finite}
Assume \eqref{eq:profile-model}--\eqref{eq:local-profile}, equality of the passive traces, and
\[
 (\rho_1-\rho_2)|_{\cyl}\in X_\rho,\qquad (\Theta_1-\Theta_2)|_D\in X_q.
\]
If the matrix in \eqref{eq:matrix} has column rank $P+N$, then $\rho_1=\rho_2$ in $\cyl$ and $\Theta_1=\Theta_2$ in $\omega$. In particular, $q_1=q_2$ throughout $\R^3$. This conclusion holds for any admissible pair of time coefficients.
\end{theorem}
\begin{proof}
Expand the source difference as $\rho_1-\rho_2=\sum_{m=1}^P d_m\zeta_m$ on $\cyl$, and the profile difference as $\Theta_1-\Theta_2=\sum_{\ell=1}^N c_\ell\chi_\ell$ on $D$. Set $x=(d_1,\ldots,d_P,c_1,\ldots,c_N)^T$. For each $r$, substitution into \eqref{eq:modal-identity} with $\psi=\psi_r$ gives
\[
 \sum_{m=1}^P G_{r,m}d_m+\sum_{\ell=1}^N G_{r,P+\ell}c_\ell=(Gx)_r=0.
\]
Together these $K$ identities give $Gx=0$. Full column rank implies $x=0$, so the source difference vanishes on $\cyl$ and the profile difference vanishes on $D$. Equation~\eqref{eq:local-profile} gives the profile equality on the rest of $\omega$.
\end{proof}

\begin{corollary}[Recovery when the source moments vanish]\label{cor:profile-block}
Suppose $S_{n_r}^{\sigma_r}=0$ for every selected channel and $(\Theta_1-\Theta_2)|_D\in X_q$. If the profile block
\begin{equation}\label{eq:profile-block}
 (G_q)_{r\ell}=-\int_D\chi_\ell M_{n_r}^{\sigma_r}\psi_r\dxp
\end{equation}
has column rank $N$, then equality of the passive traces implies $\Theta_1=\Theta_2$ on $\omega$.
\end{corollary}
\begin{proof}
Let $c$ be the vector of coefficients of the profile difference on $D$. The source term vanishes in each selected row, so \eqref{eq:modal-identity} gives $G_qc=0$. Full column rank gives $c=0$, and \eqref{eq:local-profile} extends the equality to $\omega$. Each row uses its own weight $M_{n_r}^{\sigma_r}$, with no factorization assumption on the weights.
\end{proof}

\begin{proposition}[One-dimensional rank verification]\label{prop:rank-one}
Suppose $N=1$, $\chi_1\geq0$, and $\chi_1\not\equiv0$. If $M_n^\sigma$ has a fixed sign on $D$ and is nonzero on a subset of $\{\chi_1>0\}$ of positive measure, then the boundary datum $\phi\equiv1$ gives
\[
 \int_D\chi_1M_n^\sigma\psi_{n,1}\dxp\neq0.
\]
In particular, this single row gives the cancelled-source profile block rank one.
\end{proposition}
\begin{proof}
The solution $\psi_{n,1}$ is positive. The integrand therefore has a fixed sign throughout $D$ and is nonzero on a set of positive measure.
\end{proof}
Corollary~\ref{cor:nonempty-rank} constructs a reference field that satisfies this criterion. For $N>1$, the profile columns must be linearly independent. Joint source and profile recovery further requires independence of the combined set of columns.

\begin{proposition}[Openness of rank]\label{prop:rank-open}
Fix the bases, selected channels, and boundary data. If $G$ has full column rank, it retains full column rank under sufficiently small perturbations of $Q_1$ in $L^\infty(\omega)$ and of the selected weights in $L^2(D)$, provided the perturbed potential remains nonnegative.
\end{proposition}
\begin{proof}
Let $\psi_Q$ and $\psi_{\widetilde Q}$ solve \eqref{eq:poisson-test} for the same index and boundary datum, with potentials $Q$ and $\widetilde Q$, respectively. Their difference $z=\psi_Q-\psi_{\widetilde Q}\in H_0^1(\omega)$ satisfies
\[
 \int_\omega\bigl(\nabla'z\cdot\nabla'\zeta+(Q+\lambda_n)z\zeta\bigr)\dxp
 =-\int_\omega(Q-\widetilde Q)\psi_{\widetilde Q}\zeta\dxp
\]
for every $\zeta\in H_0^1(\omega)$. Coercivity gives
\begin{equation}\label{eq:poisson-continuity}
 \norm z_{H^1(\omega)}\leq
 C\norm{Q-\widetilde Q}_{\infty}\norm{\psi_{\widetilde Q}}_2.
\end{equation}
By Cauchy--Schwarz, this estimate and convergence of the weights in $L^2(D)$ give continuity of every entry of $G$. Since the smallest singular value is positive at a matrix of full column rank, it remains positive under sufficiently small perturbations.
\end{proof}

\begin{corollary}[Local nonlinear uniqueness at a reference]\label{cor:local}
Fix an admissible reference $(\rho_*,\Theta_*)$ and consider the affine model
\begin{equation}\label{eq:affine-model}
 \rho=\rho_*+\sum_{m=1}^Pd_m\zeta_m,\qquad
 \Theta=\Theta_*+\sum_{\ell=1}^Nc_\ell\chi_\ell,
\end{equation}
subject to the standing bounds and localization, with the $\chi_\ell$ extended by zero outside $D$. Let $Q_*=Q_b+\Theta_*$ and let $U_{0,*}$ be the corresponding zero-frequency field. Define $G_*$ by \eqref{eq:matrix}, using $Q_*$ for the horizontal tests and $U_{0,*}$ for the weights. If $\rank G_*=P+N$, there exists $\varepsilon>0$ such that any two admissible configurations in this affine class with equal passive traces and
\begin{equation}\label{eq:reference-neighborhood}
 \norm{\rho_j-\rho_*}_{L^2(\cyl)}+
 \norm{\Theta_j-\Theta_*}_{L^\infty(\omega)}<\varepsilon,
 \qquad j=1,2,
\end{equation}
have the same $\rho$ and $\Theta$. No relation between the two admissible time coefficients is required.
\end{corollary}
\begin{proof}
By \eqref{eq:poisson-continuity}, the horizontal tests for $Q_1$ converge in $H^1(\omega)$ to those for $Q_*$ as $Q_1\to Q_*$ in $L^\infty(\omega)$. To compare the weights, let $U$ be the zero-frequency field for $(q,\rho)$ and set $U_*=U_{0,*}$, $q_*=\WL Q_*$, and $Z=U-U_*$. Subtracting the two field equations gives
\[
 \int_{\R^3}(\nabla Z\cdot\nabla v+qZv)\dd
 =\int_{\cyl}(\rho-\rho_*)v\dd-
 \int_{\cyl}(q-q_*)U_*v\dd.
\]
Testing with $Z$ and applying \eqref{eq:sobolev} yields
\begin{equation}\label{eq:zero-continuity}
 \norm Z_{D^{1,2}}\leq C\left(
 \norm{\rho-\rho_*}_2+
 \norm{q-q_*}_{\infty}\norm{U_*}_{L^2(\cyl)}\right).
\end{equation}
The local $L^2$ bound in \eqref{eq:sobolev} and integration against each selected vertical mode now give convergence of the weights for $U_{0,2}$ to those for $U_{0,*}$ in $L^2(D)$. Proposition~\ref{prop:rank-open} ensures that $G$ has full column rank whenever both configurations satisfy \eqref{eq:reference-neighborhood} with $\varepsilon$ sufficiently small. Theorem~\ref{thm:finite} then gives the claimed equalities.
\end{proof}

\begin{remark}[Dependence on the reference]\label{rem:reference-check}
In Theorem~\ref{thm:finite}, the horizontal tests depend on $Q_1$ and the weights on $U_{0,2}$. Thus the entries of $G$ involve both unknown configurations. At a prescribed reference, both the tests and the weights can be computed, and the resulting matrix $G_*$ gives the local uniqueness criterion of Corollary~\ref{cor:local}.
\end{remark}

\section{Cap traces, modal recursions, and sign criteria}\label{sec:caps}
To determine the sign of a modal weight from the reference coefficients, we relate the weight to the values of the reference field and its normal derivative on the two caps. Let
\begin{equation}\label{eq:reference-cap}
 U=U_{0,2},\qquad -\Delta U+q_2U=\rho_2\text{ in }\R^3,
 \qquad q_2=\WL Q_2,
\end{equation}
with $Q_2\geq0$, and set $h=\rho_2-q_2U$. Then $h$ is supported in $\overline\cyl$ and $-\Delta U=h$ in $\R^3$. Define the two cap functions by
\begin{equation}\label{eq:cap-data}
 \capd(x')=\partial_3U(x',L)-\partial_3U(x',-L),\qquad
 \capb(x')=U(x',L)-U(x',-L).
\end{equation}
We call $\capd$ the cap flux jump and $\capb$ the cap value jump. The outward normals on the upper and lower caps are $e_3$ and $-e_3$, so $\capd$ is the sum of the two outward normal derivatives.

\subsection{Regularity and exact recursions}
\begin{lemma}\label{lem:cap-regularity}
Suppose $\rho_2\in L^2(\R^3)$ and $q_2\in L^\infty(\R^3)$ are supported in $\overline\cyl$. Then $U\in H^2_{\mathrm{loc}}(\R^3)$ and
\[
 \capd,\capb\in L^2(\R^2)\cap H^{1/2}_{\mathrm{loc}}(\R^2).
\]
If $\rho_2\in L^p(\cyl)$ for some $p>3$, both cap functions are bounded and continuous on $\R^2$.
\end{lemma}
\begin{proof}
Since $h\in L^2$ has bounded support, it belongs to $L^{6/5}$. Its Newtonian potential lies in $D^{1,2}$ and solves $-\Delta\Newt h=h$, so uniqueness in $D^{1,2}$ gives $U=\Newt h$. Local elliptic regularity yields $U\in H^2_{\mathrm{loc}}$. The traces of $U$ and $\partial_3 U$ on each cap plane therefore belong locally to $H^{3/2}$ and $H^{1/2}$, respectively. The potential representation gives $U=O(|x|^{-1})$ and $\nabla U=O(|x|^{-2})$ at infinity. In particular, $\capd=O(|x'|^{-2})$, and the same decay for $\capb$ follows from
\[
 |\capb(x')|\leq2L\sup_{|t|\leq L}|\partial_3U(x',t)|=O(|x'|^{-2}).
\]
Both cap functions are thus square integrable on $\R^2$.

For $p>3$, write $U=\Newt\rho_2-\Newt(q_2U)$. The gradient of the Newtonian kernel has magnitude $(4\pi)^{-1}|x-y|^{-2}$. Its $L^{p'}(\cyl)$ norm in $y$ is bounded uniformly in $x$, since $2p'<3$. Moreover, $q_2U\in L^6(\cyl)$ by the Sobolev inequality. These estimates, applied to the two potentials with exponents $p$ and $6$, give a bounded gradient. Continuity follows by first removing a ball of radius $\varepsilon$ around the singularity and then letting $\varepsilon\downarrow0$, since the contribution of this ball tends to zero uniformly in $x$. The same argument applies to $U$ with the kernel $(4\pi|x-y|)^{-1}$. Restricting to the cap planes gives the asserted continuity and bounds.
\end{proof}

\begin{proposition}[Modal recursions]\label{prop:recursion}
Let $g_n^\sigma(x')=\int_{-L}^Lh(x',x_3)\varphi_n^\sigma(x_3)\,\mathrm dx_3$. As distributions on $\R^2$, the modal weights satisfy
\begin{align}
 (-\Delta'+\lambda_n)\mc n&=g_n^{\mathrm c}+(-1)^n\capd,\label{eq:cos-recursion}\\
 (-\Delta'+\lambda_n)\ms n&=g_n^{\mathrm s}-(-1)^n\kappa_n\capb.\label{eq:sin-recursion}
\end{align}
\end{proposition}
\begin{proof}
We test $-\Delta U=h$ on the slab $\R^2\times(-L,L)$ with $\eta(x')\varphi_n^\sigma(x_3)$, where $\eta\in C_c^\infty(\R^2)$. Integration in $x'$ gives the distribution $-\Delta'M_n^\sigma$. Since $U\in H^2_{\mathrm{loc}}$, two integrations by parts in $x_3$ yield
\[
 -\int_{-L}^L\partial_3^2U\,\varphi_n^\sigma\,\mathrm dx_3
 =-[\partial_3U\,\varphi_n^\sigma-U(\varphi_n^\sigma)']_{-L}^L
   +\lambda_nM_n^\sigma.
\]
By \eqref{eq:cap-modes}, the bracket equals $(-1)^n\capd$ for the cosine and $-(-1)^n\kappa_n\capb$ for the sine. Moving the boundary contribution to the right gives \eqref{eq:cos-recursion} and \eqref{eq:sin-recursion}.
\end{proof}
The weak test functions $\Phi$ in the proof of Lemma~\ref{lem:separated} have compact support in the open cylinder. Integration over the full slab here retains the cap terms because the cosine has nonzero endpoint values and the sine has nonzero endpoint derivatives.

\begin{lemma}[The horizontal resolvent kernel]\label{lem:kernel}
For $\lambda>0$ let $G_\lambda(x')=(2\pi)^{-1}K_0(\sqrt\lambda|x'|)$, the kernel of $(-\Delta'+\lambda)^{-1}$ on $\R^2$. Then $G_\lambda>0$,
\begin{equation}\label{eq:kernel-norms}
 \lambda\norm{G_\lambda}_1=1,\qquad
 \lambda\norm{G_\lambda}_s=c_s\lambda^{1-1/s}\quad(1\leq s<\infty),
\end{equation}
and $\lambda\int_{|x'|>\delta}G_\lambda\dxp=E(\sqrt\lambda\delta)$ tends exponentially to zero as $\sqrt\lambda\delta\to\infty$.
\end{lemma}
\begin{proof}
The modified Bessel function $K_0$ is positive, has a logarithmic singularity at zero, and decays exponentially at infinity. The resolvent equation gives $\int_{\R^2}G_\lambda\dxp=1/\lambda$. Substitution of $y'=\sqrt\lambda x'$ in the norm and tail integrals gives \eqref{eq:kernel-norms} with $c_s=\norm{G_1}_s$ and the stated exponential decay.
\end{proof}

\begin{corollary}\label{cor:recursion-inversion}
Each weight belongs to $L^2(\R^2)\cap L^6(\R^2)$ and
\begin{equation}\label{eq:recursion-inverse}
 \mc n=G_{\lambda_n}*(g_n^{\mathrm c}+(-1)^n\capd),\qquad
 \ms n=G_{\lambda_n}*(g_n^{\mathrm s}-(-1)^n\kappa_n\capb).
\end{equation}
\end{corollary}
\begin{proof}
H\"older's inequality in $x_3$ gives $\norm{M_n^\sigma}_{L^6(\R^2)}\leq(2L)^{5/6}\norm U_{L^6(\R^3)}$, so each weight defines a tempered distribution. By Cauchy--Schwarz, $g_n^\sigma\in L^2(\R^2)$, and the cap terms belong to the same space by Lemma~\ref{lem:cap-regularity}. Convolution with $G_{\lambda_n}$ therefore gives an $L^2$ solution of each equation. This solution is unique among tempered distributions because multiplication by $(|\xi|^2+\lambda_n)^{-1}$ preserves the Schwartz class. It follows that the convolutions agree with the corresponding weights.
\end{proof}

\begin{theorem}[High-mode cap asymptotics]\label{thm:cap-asymptotics}
Under the hypotheses of Lemma~\ref{lem:cap-regularity} with $\rho_2\in L^2$,
\begin{equation}\label{eq:cap-limits}
 (-1)^n\lambda_n\mc n\longrightarrow\capd,\qquad
 (-1)^{n+1}\kappa_n\ms n\longrightarrow\capb
 \quad\text{in }L^2(\R^2).
\end{equation}
\end{theorem}
\begin{proof}
By Lemma~\ref{lem:kernel}, the kernels $\lambda G_\lambda$ form an approximate identity as $\lambda\to\infty$. In the rescaled cosine formula \eqref{eq:recursion-inverse}, the cap contribution $\lambda_nG_{\lambda_n}*\capd$ therefore converges to $\capd$ in $L^2$. The remaining term has $L^2$ norm at most $\norm{g_n^{\mathrm c}}_2$. Bessel's inequality in the vertical variable gives
\[
 \sum_{n\geq1}\norm{g_n^{\mathrm c}}_{L^2(\R^2)}^2
 \leq L\norm h_{L^2(\cyl)}^2,
\]
so $\norm{g_n^{\mathrm c}}_2\to0$. In the sine formula the rescaled cap term is $\lambda_nG_{\lambda_n}*\capb$, which converges to $\capb$ in $L^2$. The remaining term has norm at most $\kappa_n^{-1}\norm{g_n^{\mathrm s}}_2$, which tends to zero by the same Bessel bound.
\end{proof}

\subsection{Strict sign and uniform convergence}
\begin{proposition}[Negative cap flux for a nonnegative source]\label{prop:negative-flux}
Suppose $q_2=0$ and $\rho_2\in L^p(\cyl)$ for some $p>3$. If $\rho_2$ is nonnegative and nonzero, then, writing $r_\pm(x',y)=|(x',\pm L)-y|$,
\begin{equation}\label{eq:negative-flux}
 \capd(x')=-\frac1{4\pi}\int_{\cyl}\rho_2(y)
 \left[\frac{L-y_3}{r_+(x',y)^3}+\frac{L+y_3}{r_-(x',y)^3}\right]\,\mathrm dy<0
\end{equation}
for every $x'\in\R^2$. In particular, on any nonempty compact set $K\subset\R^2$,
\begin{equation}\label{eq:flux-gap}
 d_0:=-\max_K\capd>0.
\end{equation}
\end{proposition}
\begin{proof}
Taking the vertical derivative of $U=\Newt\rho_2$ on each cap and subtracting gives \eqref{eq:negative-flux}. For $y\in\cyl$ both $L-y_3$ and $L+y_3$ are positive. Since $\rho_2$ is positive on a set of positive measure, the integral is strictly positive for every $x'$. The continuous function $\capd$ therefore has a strictly negative maximum on each nonempty compact set.
\end{proof}
To deduce a sign for the cosine weights from \eqref{eq:negative-flux}, we establish uniform convergence under a vertical regularity assumption on $h$.

\begin{lemma}[Uniform cosine asymptotics]\label{lem:uniform-caps}
Assume $\rho_2\in L^p(\cyl)$, $p>3$, and $\partial_3h\in L^p(\cyl)$. Then
\begin{equation}\label{eq:uniform-caps}
 \norm{(-1)^n\lambda_n\mc n-\capd}_{L^\infty(\R^2)}\longrightarrow0.
\end{equation}
\end{lemma}
\begin{proof}
By \eqref{eq:recursion-inverse}, the difference in \eqref{eq:uniform-caps} equals $\lambda_nG_{\lambda_n}*\capd-\capd+(-1)^n\lambda_nG_{\lambda_n}*g_n^{\mathrm c}$. Integrating by parts in $x_3$ gives no endpoint contribution because $\sin(\pm n\pi)=0$. Hence
\[
 g_n^{\mathrm c}=-\kappa_n^{-1}\int_{-L}^L\partial_3h\sin(\kappa_nx_3)\,\mathrm dx_3,
 \qquad
 \norm{g_n^{\mathrm c}}_p\leq\frac{(2L)^{1/p'}}{\kappa_n}\norm{\partial_3h}_p.
\]
Young's inequality and \eqref{eq:kernel-norms} give
\begin{equation}\label{eq:uniform-interior-rate}
 \norm{\lambda_nG_{\lambda_n}*g_n^{\mathrm c}}_\infty
 \leq C\kappa_n^{2/p-1}\longrightarrow0.
\end{equation}
Lemma~\ref{lem:cap-regularity} and its far-field estimate show that $\capd$ is continuous and tends to zero at infinity. It is therefore uniformly continuous. Writing $\omega_{\capd}$ for its modulus of continuity and splitting the convolution at distance $\delta$, we obtain
\[
 \norm{\lambda_nG_{\lambda_n}*\capd-\capd}_\infty
 \leq\omega_{\capd}(\delta)+2\norm{\capd}_\infty E(\kappa_n\delta).
\]
For $\delta=\kappa_n^{-1/2}$, both terms on the right tend to zero.
\end{proof}

\begin{corollary}[Signs of high cosine modes]\label{cor:high-sign}
Assume the hypotheses of Lemma~\ref{lem:uniform-caps}, and let $K\subset\R^2$ be a nonempty compact set on which $\capd\leq-d_0<0$. Then, for all sufficiently large $n$,
\begin{equation}\label{eq:high-sign}
 (-1)^n\lambda_n\mc n\leq-d_0/2\text{ on }K,
 \qquad |\mc n|\geq d_0/(2\lambda_n).
\end{equation}
In particular, $\operatorname{sign}\mc n=(-1)^{n+1}$ on $K$. If $q_2=0$, Proposition~\ref{prop:negative-flux} gives the required gap on every such $K$ for a nonnegative, nonzero source satisfying the hypotheses of Lemma~\ref{lem:uniform-caps}.
\end{corollary}
\begin{proof}
By \eqref{eq:uniform-caps} the uniform error is less than $d_0/2$ for all sufficiently large $n$, which gives both inequalities.
\end{proof}
With $K=\overline D$, the corollary supplies the weight hypothesis in Proposition~\ref{prop:one-sign}. With $K=\overline\omega$, it gives the sign and nonvanishing required in Corollary~\ref{cor:scalar-sign} whenever $\Theta_q$ has a fixed sign and is nonzero on a set of positive measure in $\omega$.

\begin{corollary}[A full-rank reference for a one-dimensional absorption space]\label{cor:nonempty-rank}
Let $D\Subset\omega$, $N=1$, $P=0$, and let $\chi_1\in L^\infty(D)$ be nonnegative and nonzero. Choose the reference $Q_b=\Theta_*=0$, $a_*=1$, with any nonnegative, nonzero $\rho_*\in C_c^\infty(\cyl)$. For every sufficiently large $n$, the reference matrix formed from the $n$th cosine and the boundary datum $1$ has rank one. Thus Corollary~\ref{cor:local} gives local uniqueness in the admissible affine profile class with this source fixed.
\end{corollary}
\begin{proof}
Proposition~\ref{prop:negative-flux} and Lemma~\ref{lem:uniform-caps} apply to $\rho_*$. Hence \eqref{eq:high-sign} gives a strict sign for $M_{n,*}^{\mathrm c}$ throughout $D$ for all sufficiently large $n$. The solution of $(-\Delta'+\lambda_n)\psi=0$ with boundary value $1$ is positive, so Proposition~\ref{prop:rank-one} gives a nonzero matrix entry.
\end{proof}
For this one-dimensional profile space, Proposition~\ref{prop:rank-open} and the continuity estimates in Corollary~\ref{cor:local} give a nonempty relatively open set of admissible references with a full-rank profile block.

\subsection{A criterion at a prescribed mode}
For a fixed cosine mode, define its column mass by
\begin{equation}\label{eq:column-mass}
 \mathfrak c_n(x')=\int_{-L}^L|h(x',x_3)\cos(\kappa_nx_3)|\,\mathrm dx_3.
\end{equation}
\begin{proposition}[Cap dominance]\label{prop:finite-sign}
For a fixed $n\geq1$, suppose
\begin{equation}\label{eq:dominance}
 \mathfrak c_n\leq-\capd\quad\text{a.e. on }\R^2,
\end{equation}
with strict inequality on a set of positive measure. Then $(-1)^n\mc n(x')<0$ for every $x'\in\R^2$.
\end{proposition}
\begin{proof}
The bound $|g_n^{\mathrm c}|\leq\mathfrak c_n$ implies that $(-1)^ng_n^{\mathrm c}+\capd$ is nonpositive and strictly negative on a set of positive measure. By \eqref{eq:recursion-inverse}, $(-1)^n\mc n$ is the convolution of this function with $G_{\lambda_n}$. Both factors are in $L^2$, so the convolution is bounded and continuous, and strict positivity of the kernel gives the asserted sign at every point.
\end{proof}
Integrating $-\Delta U=h$ in $x_3$ gives the identity
\begin{equation}\label{eq:lateral-leakage}
 -\capd=\int_{-L}^Lh\,\mathrm dx_3+\Delta'M_0,
 \qquad M_0(x')=\int_{-L}^LU(x',x_3)\,\mathrm dx_3.
\end{equation}
The term $\Delta'M_0$ is the contribution of horizontal diffusion to the flux. For a radially nonincreasing horizontal source profile we can estimate the flux from below in absolute value.

\begin{proposition}[An explicit class satisfying cap dominance]\label{prop:flat-nonempty}
Fix $L>0$, $n\geq1$, and $R\geq2L$. Let $\Psi\in L^\infty(\R^2)$ be radial, nonincreasing in radius, and compactly supported, with $0\leq\Psi\leq1$ and $\Psi=1$ on $B_R$. Suppose $\supp\Psi\Subset\omega$, and let $\varpi$ be a bounded, nonnegative, nonzero function on $(-L,L)$. Set
\begin{equation}\label{eq:gamma}
 I_\varpi=\int_{-L}^L\varpi(t)\,\mathrm dt,\qquad
 \gamma_n(\varpi)=I_\varpi^{-1}\int_{-L}^L|\varpi(t)\cos(\kappa_nt)|\,\mathrm dt\in(0,1).
\end{equation}
For the reference $a_2=1$, $q_2=0$, $\rho_2(x)=\Psi(x')\varpi(x_3)$, the condition
\begin{equation}\label{eq:flat-threshold}
 \gamma_n(\varpi)\leq\frac12-\frac LR\log\frac{3R}{2L}
\end{equation}
implies \eqref{eq:dominance}, with strict inequality on the nonempty open set $\R^2\setminus\supp\Psi$.

If $\overline{B_R}\Subset\omega$ for some $R\geq14L$, there are smooth compactly supported sources satisfying \eqref{eq:flat-threshold} for any prescribed $n$. Take $t_0=L/(2n)$, $0<\delta\leq\kappa_n^{-1}\arcsin(1/4)$, any nonnegative, nonzero $\varpi\in C_c^\infty(t_0-\delta,t_0+\delta)$, and any smooth $\Psi$ satisfying the stated conditions.
\end{proposition}
\begin{proof}
Since $h=\rho_2$, the column mass is $\mathfrak c_n=\Psi I_\varpi\gamma_n(\varpi)$. To estimate $-\capd$, set $s_\pm=L\mp y_3$ for $y_3\in(-L,L)$ and write $e(\alpha)=(\cos\alpha,\sin\alpha)$. In the horizontal integral in \eqref{eq:negative-flux}, use polar coordinates $y'=x'+t e(\alpha)$ followed by the substitution $t=s_\pm\tan\theta$. The contribution from each cap at height $y_3$ is then
\begin{equation}\label{eq:solid-angle}
 \nu_\pm(x',y_3)=\frac1{4\pi}\int_0^{2\pi}\int_0^{\pi/2}
 \Psi(x'+s_\pm\tan\theta\,e(\alpha))\sin\theta\,\mathrm d\theta\,\mathrm d\alpha,
\end{equation}
where $0\leq\nu_\pm\leq1/2$ and
\begin{equation}\label{eq:solid-flux}
 -\capd(x')=\int_{-L}^L\varpi(y_3)[\nu_+(x',y_3)+\nu_-(x',y_3)]\,\mathrm dy_3.
\end{equation}
The integrands are nonnegative, so Tonelli's theorem justifies the change in the order of integration.

Suppose first that $|x'|=r\leq R$. By rotational symmetry we may take $x'=re_1$. The distance from $x'$ to the edge of the disk along the ray $e(\alpha)$ is
\[
 \ell(\alpha)=-r\cos\alpha+\sqrt{R^2-r^2\sin^2\alpha}.
\]
On the inward half-circle, write $\alpha=\pi+\psi$ with $|\psi|\leq\pi/2$. Then $\ell(\pi+\psi)\geq R\cos\psi$. Since $\Psi=1$ on $B_R$, we may restrict \eqref{eq:solid-angle} to these directions and to $0\leq t\leq R\cos\psi$. Integration in $\theta$, followed by the bound $s_\pm\leq2L$, gives
\begin{equation}\label{eq:solid-bound}
 \nu_++\nu_-\geq\frac1{2\pi}J(2L/R),\quad
 J(\varepsilon)=\int_{-\pi/2}^{\pi/2}
 \left(1-\frac{\varepsilon}{\sqrt{\varepsilon^2+\cos^2\psi}}\right)\,\mathrm d\psi.
\end{equation}
For $0<\varepsilon\leq1$, Jordan's inequality $\sin u\geq2u/\pi$ yields
\[
 \begin{aligned}
 \pi-J(\varepsilon)
 &=2\int_0^{\pi/2}\frac{\varepsilon}{\sqrt{\varepsilon^2+\sin^2u}}\,\mathrm du\\
 &\leq\pi\varepsilon\,\operatorname{arsinh}(1/\varepsilon)
 \leq\pi\varepsilon\log(3/\varepsilon).
 \end{aligned}
\]
Thus on $|x'|\leq R$,
\[
 \nu_++\nu_-\geq\frac12-\frac LR\log\frac{3R}{2L}.
\]
If $r>R$, the segment $0\leq t\leq2r\cos\psi$ satisfies $|re_1+t e(\pi+\psi)|\leq r$. Thus $\Psi(re_1+t e(\pi+\psi))\geq\Psi(x')$ along this segment by radial monotonicity. Integrating over the inward half-circle as above gives
\[
 \nu_++\nu_-\geq\frac{\Psi(x')}{2\pi}J(L/r)
 \geq\frac{\Psi(x')}{2}\left(1-\frac Lr\log\frac{3r}{L}\right).
\]
Since $t\log(3/t)$ is increasing on $(0,1]$ and $L/r\leq2L/R\leq1$, the last expression is at least $\Psi(x')[1/2-(L/R)\log(3R/(2L))]$. The same bound holds inside the disk, where $\Psi=1$ almost everywhere. Integrating in $y_3$ using \eqref{eq:solid-flux} and applying \eqref{eq:flat-threshold}, we obtain
\[
 -\capd\geq I_\varpi\Psi\left(\frac12-\frac LR\log\frac{3R}{2L}\right)
 \geq I_\varpi\Psi\gamma_n(\varpi)=\mathfrak c_n.
\]
On $\R^2\setminus\supp\Psi$, the column mass vanishes and $-\capd$ is strictly positive by Proposition~\ref{prop:negative-flux}. This proves the strict inequality there.

For the smooth sources in the statement, the interval $(t_0-\delta,t_0+\delta)$ lies in $(-L,L)$. Since $\kappa_nt_0=\pi/2$, we have $|\cos(\kappa_nt)|\leq\sin(\kappa_n\delta)\leq1/4$ on the support of $\varpi$, and hence $\gamma_n(\varpi)\leq1/4$. The right-hand side of \eqref{eq:flat-threshold} is increasing for $R\geq2L$ and equals $1/2-(\log21)/14>1/4$ at $R=14L$.
\end{proof}

\subsection{Small reference absorption}
In a comparison with $q_2=0$, a uniqueness conclusion for the absorption gives $q_1=0$. The zero reference in Corollary~\ref{cor:nonempty-rank} yields a neighborhood in which both absorptions may be nonzero. The following estimate gives a flux gap for a specified nonzero $q_2$ by comparison with the Newtonian potential of the same source.

\begin{proposition}[Persistence under small absorption]\label{prop:small-absorption}
Let $p>3$, and suppose $\rho_2\in L^p(\cyl)$ is nonnegative and nonzero, with $\partial_3\rho_2\in L^p(\cyl)$. Let $\widetilde U=\Newt\rho_2$ and denote its cap flux jump by $\widetilde{\capd}$. For $K=\overline D$ or $K=\overline\omega$, set $d_0=-\max_K\widetilde{\capd}>0$. Define
\begin{equation}\label{eq:C12}
 C_1=\frac1{4\pi}\sup_{x\in\R^3}\norm{|x-\cdot|^{-1}}_{L^{p'}(\cyl)},\qquad
 C_2=\frac1{4\pi}\sup_{x\in\R^3}\norm{|x-\cdot|^{-2}}_{L^{p'}(\cyl)}.
\end{equation}
If $q_2=\WL Q_2\geq0$ and
\begin{equation}\label{eq:smallness}
 \norm{q_2}_{L^p(\cyl)}<\frac{d_0}{4C_1C_2\norm{\rho_2}_{L^p(\cyl)}},
\end{equation}
then $\capd\leq-d_0/2$ on $K$. Moreover $\partial_3h\in L^p(\cyl)$, and for all sufficiently high $n$,
\begin{equation}\label{eq:small-sign}
 (-1)^n\lambda_n\mc n\leq-d_0/4\quad\text{on }K.
\end{equation}
\end{proposition}
\begin{proof}
Testing the equation for $U$ with its negative part gives $U\geq0$. The same argument applied to $-\Delta(\widetilde U-U)=q_2U\geq0$ gives $U\leq\widetilde U$. Both tests are admissible in $D^{1,2}$. H\"older's inequality gives $\norm{\widetilde U}_\infty\leq C_1\norm{\rho_2}_p$. For $w=\widetilde U-U=\Newt(q_2U)$, the definition of $C_2$ gives
\[
 \norm{\partial_3w}_\infty\leq C_2\norm{q_2U}_p
 \leq C_1C_2\norm{q_2}_p\norm{\rho_2}_p.
\]
Taking the difference between the upper and lower cap traces of $\partial_3w$, we obtain
\[
 \norm{\capd-\widetilde{\capd}}_\infty
 \leq2C_1C_2\norm{q_2}_p\norm{\rho_2}_p<d_0/2.
\]
In particular, $\capd\leq-d_0/2$ on $K$. In the open cylinder $q_2$ is independent of $x_3$, so $\partial_3h=\partial_3\rho_2-q_2\partial_3U$ there. The first term belongs to $L^p(\cyl)$ by hypothesis. For the second, $q_2$ is bounded and $\nabla U$ is bounded by the potential estimate in the proof of Lemma~\ref{lem:cap-regularity}. Since $\cyl$ has finite volume, $\partial_3h\in L^p(\cyl)$. Applying Lemma~\ref{lem:uniform-caps} with this flux gap gives \eqref{eq:small-sign}.
\end{proof}
The derivative $\partial_3 h$ in this argument is taken in the interior of $\cyl$. The extension of $q_2$ by zero may have jumps at the caps.

\subsection{Leading terms of the modal weights}
The two limits in Theorem~\ref{thm:cap-asymptotics} give the expansions
\begin{equation}\label{eq:asymptotic-span}
 \mc n=\frac{(-1)^n}{\lambda_n}(\capd+o_{L^2}(1)),\qquad
 \ms n=\frac{(-1)^{n+1}}{\kappa_n}(\capb+o_{L^2}(1)).
\end{equation}
If the field is even in $x_3$, then $\capb=0$ and every sine weight vanishes by parity. In the absence of symmetry, the sign of the sine weight need not be fixed.

These limits concern the weights alone. The rows of \eqref{eq:matrix} also contain the horizontal solutions $\psi_{n,\phi}$ and the moments of the source basis, so the two cap functions do not determine the rank of $G$. The exact factorization in Theorem~\ref{thm:lowrank} imposes a condition on the full weights, including the remainders in \eqref{eq:asymptotic-span}.

\section{Completeness and recovery of a horizontal absorption profile}
\subsection{Completeness for a fixed horizontal source}\label{sec:completeness}
Let $V\in L^\infty(\omega;\R)$, $V\geq0$. We ask whether a function $h\in L^2(\omega)$ is determined by its integrals against all solutions of $(-\Delta'+V+\tau^2)\psi=0$ at a sequence of frequencies $\tau$. For each fixed $h$, these integrals determine the normal trace of a single holomorphic family.

Let $L_V$ denote the self-adjoint Dirichlet realization of $-\Delta'+V$ in $L^2(\omega)$, with
\begin{equation}\label{eq:LV}
 D(L_V)=\{u\in H_0^1(\omega):\Delta'u\in L^2(\omega)\},\qquad
 L_Vu=-\Delta'u+Vu.
\end{equation}
This operator is positive and has compact resolvent. We denote its distinct eigenvalues by $\nu_\ell$ and the corresponding orthogonal projections by $P_\ell$.

\begin{lemma}[Resolvent and normal trace estimates]\label{lem:resolvent-growth}
For $\Ree z>1$, the operator $L_V+z^2$ is invertible and
\begin{equation}\label{eq:resolvent-bound}
 \norm{(L_V+z^2)^{-1}}_{L^2\to L^2}\leq1.
\end{equation}
Its inverse depends holomorphically on $z$ as a bounded operator from $L^2(\omega)$ to $D(L_V)$ equipped with the graph norm. For $h\in L^2(\omega)$,
\begin{equation}\label{eq:normal-growth}
 \norm{\partial_\nu(L_V+z^2)^{-1}h}_{H^{-1/2}(\partial\omega)}
 \leq C_V(1+|z|^2)\norm h_2.
\end{equation}
\end{lemma}
\begin{proof}
Write $z=x+iy$, $x>1$. The distance from $-z^2$ to $[0,\infty)$ is $|z|^2>1$ if $|y|\leq x$, and $2x|y|>2$ if $|y|>x$. The spectral theorem gives \eqref{eq:resolvent-bound}. Writing $R(z)=(L_V+z^2)^{-1}$, we have $L_VR(z)=I-z^2R(z)$. Both sides are holomorphic in the $L^2$ operator norm, which gives holomorphy of $R(z)$ in the graph norm.

For $u\in D(L_V)$, the energy form and the equation give
\[
 \norm{\nabla'u}_2^2\leq(L_Vu,u)\leq\norm{L_Vu}_2\norm u_2,
 \qquad \norm{\Delta'u}_2\leq\norm{L_Vu}_2+\norm V_\infty\norm u_2.
\]
Thus the graph norm controls the $E(\omega)$ norm. In particular, the weak normal trace is continuous on $D(L_V)$. For $u=R(z)h$ we have $\norm u_2\leq\norm h_2$ and $\norm{L_Vu}_2\leq(1+|z|^2)\norm h_2$, which yield \eqref{eq:normal-growth}.
\end{proof}

\begin{lemma}[Orthogonality and the normal trace]\label{lem:orthogonal-normal}
If $h\in L^2(\omega)$ and $\kappa>0$ satisfy
\begin{equation}\label{eq:orthogonal-one}
 \int_\omega h\psi\dxp=0\quad\text{for every }\psi\in\HH{V+\kappa^2}{\omega},
\end{equation}
then $\partial_\nu(L_V+\kappa^2)^{-1}h=0$ in $H^{-1/2}(\partial\omega)$.
\end{lemma}
\begin{proof}
Set $w=(L_V+\kappa^2)^{-1}h$. Given $\phi\in H^{1/2}(\partial\omega)$, let $\psi_\phi$ solve the homogeneous Dirichlet problem with trace $\phi$. Both $w$ and $\psi_\phi$ belong to $E(\omega)$, and $w$ has zero trace. Green's identity therefore gives
\[
 \int_\omega h\psi_\phi\dxp=-\langle\partial_\nu w,\phi\rangle .
\]
The left-hand side vanishes by \eqref{eq:orthogonal-one}. Since $\phi$ is arbitrary, $\partial_\nu w=0$.
\end{proof}

\begin{lemma}[Cauchy uniqueness for Dirichlet eigenfunctions]\label{lem:eigen-cauchy}
If $u\in D(L_V)$, $L_Vu=\nu u$, and $\partial_\nu u=0$, then $u=0$.
\end{lemma}
\begin{proof}
The zero extension $u^e$ lies in $H^1(\R^2)$. Since the normal trace also vanishes, \eqref{eq:weak-normal} gives
\[
 -\Delta'u^e+(V-\nu)\ind_\omega u^e=0\quad\text{in }\mathcal D'(\R^2),
\]
where the potential is extended by zero outside $\omega$. The extended potential is bounded, so $u^e\in H^2_{\mathrm{loc}}(\R^2)$. Since $u^e$ vanishes on an exterior open set, weak unique continuation applied to its real and imaginary parts gives $u^e=0$ throughout $\R^2$ \cite{Aronszajn1957}.
\end{proof}

\begin{theorem}[Completeness at a sequence of frequencies]\label{thm:completeness}
Let $\tau_n$, $n\in\mathcal I$, be distinct positive frequencies tending to infinity such that
\begin{equation}\label{eq:divergent-frequency}
 \sum_{n\in\mathcal I}\frac1{\tau_n}=\infty.
\end{equation}
If $h\in L^2(\omega)$ satisfies
\begin{equation}\label{eq:all-orthogonal}
 \int_\omega h\psi\dxp=0
 \quad\text{for all }\psi\in\HH{V+\tau_n^2}{\omega},\ n\in\mathcal I,
\end{equation}
then $h=0$ a.e. in $\omega$.
\end{theorem}
\begin{proof}
Omit the finitely many $\tau_n\leq1$. For $\Ree z>1$, put
\[
 N_h(z)=\partial_\nu(L_V+z^2)^{-1}h.
\]
By Lemma~\ref{lem:resolvent-growth}, $(z+1)^{-2}N_h(z)$ is bounded and holomorphic there. Lemma~\ref{lem:orthogonal-normal} gives $N_h(\tau_n)=0$ for every remaining index. Hence for each $\phi\in H^{1/2}(\partial\omega)$ the bounded holomorphic function
\[
 F_\phi(z)=\langle(z+1)^{-2}N_h(z),\phi\rangle
\]
vanishes at every $\tau_n$. If $F_\phi$ were nonzero, the half-plane Blaschke condition of Lemma~\ref{lem:blaschke} would give
\[
 \sum_{n\in\mathcal I}\frac{\tau_n-1}{1+(\tau_n-1)^2}<\infty .
\]
The summand is asymptotic to $1/\tau_n$, contradicting \eqref{eq:divergent-frequency}. It follows that $F_\phi\equiv0$ for every $\phi$, and hence $N_h\equiv0$.

The function $G_h(\zeta)=\partial_\nu(L_V+\zeta)^{-1}h$ is holomorphic on the connected set $\C\setminus\{-\nu_\ell:\ell\geq1\}$. Since $G_h(z^2)=N_h(z)$ for real $z>1$, the identity theorem gives $G_h=0$ on this set. Near $-\nu_\ell$ the spectral decomposition gives
\[
 (L_V+\zeta)^{-1}=\frac{P_\ell}{\zeta+\nu_\ell}+R_\ell(\zeta),
\]
where $R_\ell$ is holomorphic with values in the bounded operators from $L^2(\omega)$ to $D(L_V)$. Taking the weak normal trace of the residue gives $\partial_\nu P_\ell h=0$. By Lemma~\ref{lem:eigen-cauchy}, $P_\ell h=0$ for every $\ell$. The eigenspaces span $L^2(\omega)$, so $h=0$.
\end{proof}
The complement of $\overline\omega$ may have bounded components. The unique continuation argument uses the zero extension on the entire plane.

\subsection{Recovery under an exact factorization of the moments}\label{sec:lowrank}
At a given frequency, the sine and cosine identities admit the same horizontal test function. When the two weights are linear combinations of fixed functions on $D$, the two identities yield orthogonality relations to which Theorem~\ref{thm:completeness} applies.

\begin{theorem}[Recovery from one or two horizontal factors]\label{thm:lowrank}
Assume \eqref{eq:profile-model}--\eqref{eq:local-profile} and $\Lambda_1^I=\Lambda_2^I$. Let $r\in\{1,2\}$, and suppose there are real functions $A_1,\ldots,A_r\in L^\infty(D)$, a constant $A_0>0$, and a set $\mathcal I\subset\N$ such that
\begin{align}
 \left(\sum_{s=1}^r|A_s(x')|^2\right)^{1/2}&\geq A_0\quad\text{a.e. on }D,\label{eq:A-nondegenerate}\\
 \sum_{n\in\mathcal I}\frac1n&=\infty.\label{eq:index-divergence}
\end{align}
For each $n\in\mathcal I$, suppose that $S_n^{\mathrm c}=S_n^{\mathrm s}=0$ a.e. in $\omega$ and that a real $2\times r$ matrix $B_n$ of column rank $r$ satisfies
\begin{equation}\label{eq:moment-factorization}
 \begin{pmatrix}\mc n\\\ms n\end{pmatrix}
 =B_n\begin{pmatrix}A_1\\\vdots\\A_r\end{pmatrix}
 \quad\text{a.e. on }D.
\end{equation}
Then $\Theta_1=\Theta_2$ a.e. in $\omega$, and $q_1=q_2$ a.e. in $\R^3$.
\end{theorem}
\begin{proof}
Fix $n\in\mathcal I$ and $\psi\in\HH{Q_1+\lambda_n}{\omega}$. For $1\leq s\leq r$, put
\[
 x_s(\psi)=\int_D(\Theta_1-\Theta_2)A_s\psi\dxp.
\]
Since both source moments vanish, \eqref{eq:cancelled-modal} and \eqref{eq:moment-factorization} give $B_n(x_1(\psi),\ldots,x_r(\psi))^T=0$. Full column rank gives $x_s(\psi)=0$ for every $s$. Extend $(\Theta_1-\Theta_2)A_s$ by zero from $D$ to a function $h_s\in L^2(\omega)$. For each $s$, the same $h_s$ satisfies \eqref{eq:all-orthogonal} with $V=Q_1$ at every frequency $\tau_n=\kappa_n=n\pi/L$, $n\in\mathcal I$. By \eqref{eq:index-divergence} and Theorem~\ref{thm:completeness}, each $h_s$ vanishes. The lower bound \eqref{eq:A-nondegenerate} gives $\Theta_1=\Theta_2$ on $D$, and \eqref{eq:local-profile} gives equality on the rest of $\omega$.
\end{proof}
The proof uses injectivity of $B_n$ at each selected index and allows its smallest singular value to tend to zero. For general weights the function tested at frequency $\kappa_n$ would instead be the zero extension of $(\Theta_1-\Theta_2)M_n^\sigma$ from $D$. This function varies with $n$. Its orthogonality at $\kappa_n$ cannot supply a sequence of zeros of the normal resolvent trace for a single fixed source, as required in Theorem~\ref{thm:completeness}.

\begin{corollary}[Separated reference fields]\label{cor:separation-rank}
Assume \eqref{eq:profile-model}--\eqref{eq:local-profile} and $\Lambda_1^I=\Lambda_2^I$. Suppose that on $D\times(-L,L)$ the reference field has the form
\begin{equation}\label{eq:field-separation}
 U_{0,2}(x',x_3)=\sum_{s=1}^r A_s(x')B_s(x_3),\qquad r\in\{1,2\},
\end{equation}
with real $A_s\in L^\infty(D)$ and $B_s\in L^2(-L,L)$ satisfying \eqref{eq:A-nondegenerate} for the horizontal factors. Define
\begin{equation}\label{eq:B-matrix}
 B_n=\begin{pmatrix}
 \int_{-L}^LB_1\pc n&\cdots&\int_{-L}^LB_r\pc n\\
 \int_{-L}^LB_1\ps n&\cdots&\int_{-L}^LB_r\ps n
 \end{pmatrix},
\end{equation}
where the integrals are in $x_3$. If on an index set satisfying \eqref{eq:index-divergence} every $B_n$ has column rank $r$ and both source moments vanish, then $\Theta_1=\Theta_2$ in $\omega$ and $q_1=q_2$ in $\R^3$.
\end{corollary}
\begin{proof}
Integration of \eqref{eq:field-separation} against $\pc n$ and $\ps n$ gives \eqref{eq:moment-factorization}. The conclusion follows from Theorem~\ref{thm:lowrank}.
\end{proof}
Condition \eqref{eq:moment-factorization} concerns only the selected moments. For instance, adding a term independent of $x_3$ to the field leaves all the moments with $n\geq1$ unchanged.

\begin{proposition}[A reference field of separation rank two]\label{prop:lowrank-nonempty}
For $D\Subset\omega$ there is an admissible reference with $a_2=1$, $q_2=0$, and $U_{0,2}\in C_c^\infty(\cyl)$ of separation rank two on $D\times(-L,L)$ for which every matrix \eqref{eq:B-matrix} is invertible. The corresponding effective source changes sign. If $\rho_1-\rho_2=\WL R$, both source moments vanish for every $n\geq1$.
\end{proposition}
\begin{proof}
Choose real $A_1,A_2\in C_c^\infty(\omega)$ with $A_1=1$ near $\overline D$ and $A_2$ nonconstant on $D$. Their restrictions to $D$ are linearly independent and satisfy \eqref{eq:A-nondegenerate}.

Fix $0<\ell<L$ and let $K=[-\ell,\ell]$. The even and odd subspaces of the real Fr\'echet space $\mathcal D_K=\{B\in C^\infty(\R):\supp B\subset K\}$ are closed. For each $n\geq1$, the functional
\[
 B\longmapsto\int_{-L}^LB(x_3)\cos(\kappa_nx_3)\,\mathrm dx_3
\]
is continuous on the even subspace. It is nonzero there, since the cosine is even and is positive near zero. Its kernel is therefore closed and nowhere dense. By Baire's theorem there exists an even $B_1$ for which all these coefficients are nonzero. On the odd subspace the sine functionals are likewise nonzero, as one sees by testing against the odd part of a bump supported where the sine is positive in $(0,\ell)$. A second application of Baire's theorem gives an odd $B_2$ whose sine coefficients are all nonzero. By parity, every matrix in \eqref{eq:B-matrix} is diagonal with nonzero diagonal entries.

Set $U=A_1B_1+A_2B_2$. The horizontal factors are linearly independent on $D$, and the two nonzero vertical factors have opposite parities, so $U$ has separation rank two there. Extend $U$ by zero to $\R^3$ and set $\rho_2=f_2=-\Delta U$, $a_2=1$, and $q_2=0$. Uniqueness in $D^{1,2}$ gives $U_{0,2}=U$. Since a compactly supported harmonic function vanishes, $\rho_2$ is nonzero. Its integral is zero, so it changes sign. Finally, a difference of the form $\WL R$ is constant in $x_3$ on the cylinder and has zero sine and cosine moments at every $n\geq1$.
\end{proof}

\begin{lemma}[Nonnegative sources and compactly supported fields]\label{lem:compact-positive}
Let $q\in L^\infty(\R^3)$ be nonnegative, and let $U_*\in D^{1,2}$ have compact support with $\rho=(-\Delta+q)U_*\in L^2$. If $\rho\geq0$, then $U_*=0$ and $\rho=0$.
\end{lemma}
\begin{proof}
Since $U_*$ has compact support, it belongs to $H^1(\R^3)$. Testing the equation with its negative part gives $U_*\geq0$. The identity $\Delta U_*=qU_*-\rho$ gives $U_*\in H^2_{\mathrm{loc}}(\R^3)$. The weak Harnack inequality for the nonnegative supersolution $U_*$ implies that its continuous representative is either strictly positive or identically zero. It vanishes on an exterior open set, hence $U_*=0$ and $\rho=0$.
\end{proof}

\begin{remark}[Sign of the reference source]\label{rem:nonempty-limits}
For the field $U$ in Proposition~\ref{prop:lowrank-nonempty}, one may prescribe any admissible $q_2$ and set $\rho_2=(-\Delta+q_2)U$. The field and all its moments are then unchanged. Lemma~\ref{lem:compact-positive} shows that a nonzero nonnegative reference source cannot arise in this way. The sign condition in the following corollary concerns the difference of the two effective sources.
\end{remark}

\subsubsection{Recovery of the remaining parameters}
\begin{corollary}\label{cor:full-chain}
Suppose that the passive traces agree and that $q_1=q_2=q$ has been obtained from Proposition~\ref{prop:one-sign}, Theorem~\ref{thm:finite}, Corollary~\ref{cor:profile-block}, or Theorem~\ref{thm:lowrank}. If $\rho_1-\rho_2$ has a fixed sign on $\cyl$, then $\rho_1=\rho_2$. If, in addition, \eqref{eq:a-model} and \eqref{eq:capacity-nondegenerate} hold, then $q_1=q_2$, $c_1=c_2$, and $f_1=f_2$ in $\R^3$.
\end{corollary}
\begin{proof}
For common absorption, \eqref{eq:zero-identity} gives $\int_{\cyl}(\rho_1-\rho_2)v\dd=0$ for every $v\in\HH q{\cyl}$. The solution with boundary trace one is positive, so the sign condition forces $\rho_1=\rho_2$. Theorem~\ref{thm:capacity} then gives equality of the time coefficients and initial states.
\end{proof}

\section{Open questions}
For a fixed finite set of modes and boundary tests, full column rank in Theorem~\ref{thm:finite} persists under small perturbations of the reference. Corollary~\ref{cor:nonempty-rank} constructs such a reference when the effective source is fixed and the absorption space is one-dimensional. For higher-dimensional spaces it remains to identify classes of source and absorption contrasts for which a full-rank reference exists. A stability estimate would also have to control perturbations of the modal identities in terms of errors in the measured temperature trace.

Corollary~\ref{cor:high-sign} leaves open how large the mode number must be for the cosine weights to have the asserted sign. The estimate in Lemma~\ref{lem:uniform-caps} relates this threshold to the flux gap, the modulus of continuity of $\capd$, and the interior error in \eqref{eq:uniform-interior-rate}. At a prescribed mode, Proposition~\ref{prop:flat-nonempty} gives a sufficient geometric condition for cap dominance. It remains to describe which other source profiles satisfy this inequality.

For infinite-dimensional absorption profiles, Proposition~\ref{prop:lowrank-nonempty} supplies a rank-two example with a sign-changing source. A nonnegative, nonzero source would require a reference field of unbounded support by Lemma~\ref{lem:compact-positive}. Whether general mode-dependent weights suffice for uniqueness, either from one passive observation or from several experiments with different initial states, remains open.

\section*{Declarations}
\noindent\textit{Funding.} This research received no specific grant from any funding agency in the public, commercial, or not-for-profit sectors.

\smallskip\noindent\textit{Data availability.} No datasets were generated or analyzed in this study.

\smallskip\noindent\textit{Conflict of interest.} No competing interests are declared.

\end{document}